%% file: main_arxiv.tex
\documentclass[opre]{informs3}

\allowdisplaybreaks

\RequirePackage{tgtermes}
\RequirePackage{newtxtext}
\RequirePackage{newtxmath}
\RequirePackage{endnotes}
\usepackage{changepage}

\OneAndAHalfSpacedXI

\input{preamble}

\usepackage{natbib}
 \bibpunct[, ]{(}{)}{,}{a}{}{,}%
 \def\bibfont{\small}%
\renewenvironment{proof}[1][Proof]{%
  \par\noindent{\itshape #1.} \ignorespaces
}{%
  \hfill\Halmos\par
}

\renewcommand{\paragraph}[1]{\subsubsection*{#1}}

\EquationsNumberedThrough    

\TheoremsNumberedThrough     
\ECRepeatTheorems  %

\MANUSCRIPTNO{} 

\begin{document}

\RUNAUTHOR{Amiri and Udenio}
\RUNTITLE{Delay-Aware Credit Assignment for Policy Gradient Methods in Inventory Control}
\TITLE{Delay-Aware Credit Assignment for Policy Gradient Methods in Inventory Control}

\ARTICLEAUTHORS{%

\AUTHOR{Nele H. Amiri}
\AFF{Department of Decision Sciences and Information Management,
KU Leuven, \EMAIL{nelehelena.thomsen@kuleuven.be}}

\AUTHOR{Maximiliano Udenio}
\AFF{Department of Decision Sciences and Information Management,
KU Leuven, \EMAIL{maxi.udenio@kuleuven.be}}
} 

\ABSTRACT{%
\input{sections/0_abstract}
}%


\maketitle

\input{sections/1_intro}
\input{sections/2_literature}
\input{sections/3_background}
\input{sections/4_algorithm}
\input{sections/5_experiments}
\input{sections/6_conclusions}

\clearpage

\bibliographystyle{informs2014} 
\bibliography{bibliography} 


%
%
%

\newpage

\AtBeginEnvironment{APPENDICES}{%
  \renewcommand{\theHsection}{appendix.\Alph{section}}%
  \renewcommand{\theHsubsection}{\theHsection.\arabic{subsection}}%
  \renewcommand{\theHsubsubsection}{\theHsubsection.\arabic{subsubsection}}%
  \renewcommand{\theHfigure}{\theHsection.\arabic{figure}}%
  \renewcommand{\theHtable}{\theHsection.\arabic{table}}%
  \renewcommand{\theHequation}{\theHsection.\arabic{equation}}%
  \renewcommand{\theHtheorem}{\theHsection.\arabic{theorem}}%
}
\makeatother

\crefalias{section}{appendix}
\begin{APPENDICES}
\OneAndAHalfSpacedXI 

\input{sections/7_appendix}

\end{APPENDICES}

\end{document}

%% file: preamble.tex
\usepackage{amsmath,amsfonts,cancel}
\usepackage{pgfplots} 
\usepackage{adjustbox}
\usepackage[shortlabels]{enumitem}
\usepackage{algorithm}
\usepackage{algpseudocode} 
\usepackage[table]{xcolor}
\definecolor{royalblue}{RGB}{54,97,223}
\definecolor{nupurple}{RGB}{64,31,104}
\definecolor{kulblue}{RGB}{36,146,178}
\definecolor{indigoblue}{RGB}{110,141,237}
\definecolor{lightred}{RGB}{255,110,103}
\definecolor{darkorange}{RGB}{205,144,50}
\definecolor{darkcyan}{RGB}{57,167,208}
\definecolor{delayedcolor}{RGB}{165, 24, 20}  
\definecolor{maskedcolor}{RGB}{126, 117, 189}  
\definecolor{vanillacolor}{RGB}{60, 182, 199}  

\definecolor{LightBlue}{RGB}{143, 169, 204}
\definecolor{LightRed}{RGB}{230, 0, 73}
\definecolor{DarkRed}{RGB}{130, 37, 23}
\definecolor{DarkPurple}{RGB}{69, 33, 176}
\definecolor{Blue}{RGB}{37, 83, 255}
\definecolor{Grey}{RGB}{140, 142, 149}

\definecolor{color_blue}{RGB}{0,84,159}
\definecolor{color_blue_light}{RGB}{120,165,215}
\definecolor{color_orange}{RGB}{214,110,0}
\definecolor{color_gray}{RGB}{125,125,125}
\definecolor{color_red}{RGB}{170,30,30}

\usepackage{mathtools}
\usepackage{dsfont}
\usepackage{boldline} 
\usepackage{tcolorbox}
\usepackage{booktabs}
\usepackage{xspace}
\usepackage{caption}
\usepackage{subcaption}
\usepackage{tensor}
\usepackage{natbib}

\algnewcommand{\Inputs}[1]{  
  \State \textbf{Inputs:}
  \Statex \hspace*{\algorithmicindent}\parbox[t]{.8\linewidth}{\raggedright #1}
}
\algnewcommand{\Initialize}[1]{
  \State \textbf{Initialize:}
  \Statex \hspace*{\algorithmicindent}\parbox[t]{.8\linewidth}{\raggedright #1}
}
\algrenewcommand\algorithmicloop{}  

\usepackage{placeins}
\usepackage[colorlinks=true,breaklinks=true,bookmarks=true,urlcolor=magenta,citecolor=magenta,linkcolor=magenta,bookmarksopen=false,draft=false]{hyperref}
\usepackage[capitalize]{cleveref}

\usepackage{etoolbox}
\makeatletter
\@ifundefined{theoremstyle}{
  \usepackage{amsthm}
  \newtheorem{lemma}{Lemma}
  
  \newtheorem{definition}{Definition}
  
  \theoremstyle{definition}
  \newtheorem{remark}{Remark}

}{}
\makeatother

\usepackage{thmtools}
\usepackage{thm-restate}

\usepackage{multirow}

\crefname{assumption}{assumption}{assumptions}
\crefname{algocf}{algorithm}{algorithm}

\makeatletter
\newcommand{\setalgorithmname}[1]{\renewcommand{\ALG@name}{#1}}
\makeatother

\newcommand{\Var}[1]{\mathrm{Var} \left[ #1 \right]}

\renewcommand{\Pr}{\mathbb{P}}
\newcommand{\E}{\mathbb{E}}

\DeclarePairedDelimiter{\abs}{\lvert}{\rvert}

\mathchardef\mhyphen="2D 
\ifdefined \argmin
\else \DeclareMathOperator*{\argmin}{arg\,min}
\fi
\ifdefined \argmax
\else \DeclareMathOperator*{\argmax}{arg\,max}
\fi
\DeclarePairedDelimiter{\norm}{\lVert}{\rVert}

\let\originalleft\left
\let\originalright\right
\renewcommand{\left}{\mathopen{}\mathclose\bgroup\originalleft}
\renewcommand{\right}{\aftergroup\egroup\originalright}

\usepackage{comment}

\usepackage{graphics}
\usepackage{float}
\pgfplotsset{compat=1.18} 

\usepackage{tikz}
\usetikzlibrary{patterns}
\usetikzlibrary{positioning, angles, quotes, calc, arrows.meta}
\usetikzlibrary{decorations.pathreplacing}
\usepgfplotslibrary{fillbetween}
\usepgfplotslibrary{groupplots}

\usepackage{pgfkeys}

\usepackage{subfiles} 

\newcommand{\gshift}{\hat{g}^{\mathrm{shift}}\xspace}
\newcommand{\Gshift}{G^{\mathrm{shift}}\xspace}

\newcommand{\gboot}{\hat{g}^{\mathrm{boot}}\xspace}
\newcommand{\Gboot}{G^{\mathrm{boot}}\xspace}

\newcommand{\Gpre}{G^{\mathrm{pre}}\xspace}
\newcommand{\Gl}{\ensuremath{G^{\lambda}}\xspace}

\newcommand{\BEPG}{BEPG$(\lambda)$\xspace}
\newcommand{\BEPGL}[1]{\ensuremath{\mathrm{BEPG}\left(#1\right)}}

\newcommand{\pd}{\partial^{\mathrm{d}}}
\newcommand{\ind}{\mathbf{1}}
\newcommand{\Cov}{\mathrm{Cov}}

%% file: sections/0_abstract.tex
Replenishment lead times are a defining characteristic of inventory systems and a fundamental obstacle to learning-based control. The temporal separation between ordering decisions and their consequences makes it difficult to identify the extent to which past orders are responsible for observed outcomes. Standard model-free reinforcement learning algorithms rely on temporal proximity to propagate reward signals, a heuristic that often leads to an undifferentiated attribution of causal relations in delayed environments. For single-item, periodic-review lost-sales systems with deterministic lead times, we propose \BEPG, a family of policy gradient estimators that instead reads the credit structure off the inventory balance equations. 
The construction modifies only the return and therefore applies to any score function method. Under an exact critic, the estimators are unbiased, their variance reduction over Monte Carlo grows with the lead time, and the parameter $\lambda$ requires no tuning. In simulations across lead times, demand distributions, and cost ratios, \BEPGL{0} with a state-dependent baseline outperforms REINFORCE with the analogous baseline on every instance, needs 2.83 times fewer interactions to reach the same cost, and reduces the gradient variance by more than three orders of magnitude at long lead times. It matches generalized advantage estimation with its best constant trace, without a trace parameter to tune.

%% file: sections/1_intro.tex
\section{Introduction} \label{sec:intro}

Replenishment lead times are among the principal factors governing the complexity of inventory control \citep{vinson1972cost,zipkin2000foundations,goldberg2016asymptotic,amiri2026non}. When order fulfillment is delayed, the consequences of replenishment decisions, such as stockouts or excess inventory, are not immediately observable but instead materialize only after the order arrives and demand is realized. 
This temporal separation between actions and outcomes makes inventory control inherently difficult and necessitates costly safety stock to buffer against uncertainty over the replenishment interval. Lead times also play a critical role in supply chain resilience, influencing how disruptions propagate through the system and how quickly it can recover from unexpected shocks \citep{colicchia2010increasing,chang2019effect}. As supply chains become increasingly globalized and exposed to operational uncertainty, developing control methods that can effectively cope with long replenishment delays is therefore of both theoretical and practical importance.

Deep reinforcement learning (DRL) has recently gained traction as a powerful paradigm for solving complex inventory control problems \citep{gijsbrechts2022can,madeka2022deep,meisheri2022learning,alvo2023deep,dehaybe2024deep,xie2026deepstock}. Unlike classical dynamic programming methods, which become computationally intractable in large state spaces, DRL leverages function approximation to learn scalable policies. Among DRL approaches, policy gradient methods are particularly attractive because they directly optimize parameterized policies in large, high-dimensional, and continuous state-action spaces and have demonstrated strong empirical performance across a wide range of sequential decision-making tasks \citep{williams1992simple,sutton1999policy,lillicrap2015continuous,schulman2015trust,schulman2017proximal}.

Applying DRL to systems with lead times and demand censoring, however, remains difficult. Replenishment lead times separate a decision from its consequences, which gives rise to the temporal credit assignment problem. Learning algorithms must identify which past actions are responsible for outcomes that are observed only after a delay. Informative credit assignment is essential for constructing useful learning signals and is widely recognized as one of the central challenges in reinforcement learning \citep{sutton1984temporal,pignatelli2023survey}.

Standard credit assignment mechanisms weight rewards by their temporal distance from the decision. In Monte Carlo policy gradient methods, each reward that follows an action enters the learning signal discounted geometrically in the number of periods separating the two, and in temporal difference (TD) learning the same geometric factor governs how far reward information is propagated backward along a trajectory \citep{sutton1984temporal,sutton1998reinforcement}. The weight attached to a reward is a function of elapsed time alone, and does not depend on whether the action could have influenced that reward. 
In delayed Markov decision processes (MDPs), such estimators are undifferentiated since they do not distinguish between actions that are causally responsible for an outcome and those that merely happen to occur shortly beforehand. Every decision along a trajectory is credited with the same realized reward stream, irrespective of which of those rewards it could have influenced. Uninformative components contribute nothing in expectation, but their fluctuation remains in the gradient estimate,
so the learning signal is diluted across many intermediate decisions, increasing the variance of the gradient 
\citep{mesnard2020counterfactual,pignatelli2023survey}.

Policy gradient algorithms require no model of the system dynamics, and consequently make no use of structure that is fully known in an inventory system, where the balance equations are given and the lead time is known or observed. The timing of an order's effect follows from the lead time, and the duration of that effect is determined by an inventory trajectory the decision maker observes. Despite the availability of this structural information, existing reinforcement learning approaches rely on generic credit assignment mechanisms that are agnostic to inventory dynamics. These approaches typically augment the state representation to include outstanding orders and then apply standard reinforcement learning algorithms without further modification \citep{gijsbrechts2022can,meisheri2022learning,oroojlooyjadid2022deep}. State augmentation restores the Markov property, but these methods leave the estimator to infer from data a delay structure that is available in closed form.

This raises the question of whether the known structure of an inventory system can be used to improve credit assignment in policy gradient methods, without introducing bias and without access to uncensored demand. We address this through three research questions.
\begin{enumerate}[label=\textbf{RQ\arabic*.}, leftmargin=*]
  \item \textit{Which properties of lost-sales dynamics determine the periods in which an order influences the costs, and are they observable under demand censoring?}
  \item \textit{How can these properties be used to design a policy gradient estimator that remains unbiased and has lower variance than the Monte Carlo estimator?}
  \item \textit{Does the resulting estimator improve learning empirically, and how does the improvement depend on the lead time, the cost ratio, and the underlying demand distribution?}
\end{enumerate}

\subsection{Contributions}
We consider single-item, periodic-review lost-sales systems with a deterministic lead time $L$ and the objective of minimizing cumulative holding and lost-sales costs. Our contributions are threefold. 

\begin{itemize}
    \item To answer RQ1, we identify two properties of lost-sales dynamics with lead times, both of which the decision maker observes under demand censoring. First, an order placed in period $t$ affects no cost before period $t+L$, so the costs of the intervening periods are conditionally mean-independent of it. Second, from the first period after arrival that ends with a stockout, the inventory trajectory is no longer sensitive to the size of that order, because the subsequent on-hand level is the arriving order alone. Past that period the order acts only through the orders placed in the meantime. 
    \item Addressing RQ2, we convert the two properties into a single-parameter family of score function estimators, \BEPG, which shifts the start of the return from the decision period to the arrival period and replaces that stream beyond the first subsequent stockout by a value estimate, with the parameter $\lambda$ controlling how sharply the replacement takes effect. The construction modifies the return only and leaves the score function untouched, so it applies to any policy gradient method that weights a score by a sampled return. We instantiate it on REINFORCE, with a learned critic supplying the value estimate.
    The family is unbiased for every $\lambda$ under an exact critic. The shift lowers the term-wise variance of the gradient estimate by an amount that grows quadratically in the effective length of the discarded block and therefore with the lead time. Replacing the reward stream at any stopping time past the arrival period is a Rao--Blackwellization, so under an exact critic it can only lower variance further. The return modification is read off the realized sales rather than tuned or learned, and every return of a rollout is available from one backward pass.
    \item RQ3 is answered through an evaluation of the estimators on a set of lost-sales instances spanning lead times, demand families, and cost ratios, as an ablation in which all configurations share the policy class and training procedure and differ only in the credit assignment mechanism.
    \BEPGL{0} with a state-dependent baseline is cheaper than REINFORCE with the analogous baseline on every instance and reaches its final cost with 2.83 times fewer interactions. The improvement grows with the lead time, from 1.9\% at $L = 1$ to 13.8\% at $L = 25$ in the area under the learning curve. The gradient variance falls by a factor of 56 at $L = 5$ and by more than three orders of magnitude for $L \geq 10$. Bootstrapping at $\lambda = 0$ yields the lowest variance across the $\lambda$ grid, so the parameter requires no tuning. \BEPGL{0} matches the cost of generalized advantage estimation with its best constant trace and shows no detectable gradient bias, whereas constant traces are detectably biased on several instances.
\end{itemize}

\subsection{Paper Organization}
The remainder of this paper is structured as follows. \Cref{sec:literature} reviews related work on credit assignment in delayed MDPs and on inventory control. \Cref{sec:background} formalizes the mathematical background of inventory systems with lead times and standard policy gradient RL algorithms. \Cref{sec:algorithm} presents our core algorithmic design. It derives two structural properties of lost-sales dynamics, converts them into the \BEPG family of estimators, and states unbiasedness and variance guarantees. \Cref{sec:experiments} reports the simulation study, and \Cref{sec:conclusions} concludes.

%% file: sections/2_literature.tex
\section{Related Work} \label{sec:literature}

This paper draws on the theory of lost-sales inventory systems with positive lead times, the study of delayed MDPs, and work on temporal credit assignment in policy gradient methods. We review each and close with reinforcement learning approaches to inventory control with lead times. We refer the reader to \citet{bijvank2011lost}  for a detailed overview of lost-sales inventory models, to \citet{pignatelli2023survey} for the credit assignment problem in DRL, and to \citet{liotet2023delays} for methods for delayed MDPs.

\paragraph{Lost-Sales Inventory Systems and Demand Censoring.}
Lost-sales systems with positive lead times are among the classical hard problems of inventory theory. \citet{karlin1958inventory} prove that the optimal policy depends on the entire vector of outstanding orders rather than on the scalar inventory level, so the state dimension grows with the lead time.
The resulting dynamic program becomes computationally prohibitive even for moderate lead times \citep{zipkin2008old}. This intractability has motivated a substantial literature on structured policies and approximation methods. \citet{goldberg2016asymptotic} prove that a constant-order policy, which ignores the system state entirely, becomes asymptotically optimal as the lead time grows, and \citet{huh2009asymptotic} show that order-up-to policies become asymptotically optimal as the lost-sales penalty grows relative to the holding cost. \citet{xin2021understanding} establishes strong performance guarantees for capped base-stock policies, which combine an order-up-to target with a cap on the order quantity. More recently, \citet{agrawal2022learning} develop a learning algorithm for lost-sales systems with lead times. Together, these results illustrate the computational and informational challenges that arise when inventory decisions must be made under both delayed replenishment and censored demand.

\paragraph{Delayed Markov Decision Processes.}
Inventory systems with lead times are an instance of the broader class of control problems in which the consequences of an action materialize only after a lag. Applying standard reinforcement learning algorithms to such delayed MDPs can degrade performance severely, since the learner must associate actions with outcomes separated by many intervening transitions \citep{firoiu2018human,karamzade2024reinforcement,wang2024addressing}. The classical solution is state augmentation. \citet{altman1992closed} establish that a process with a constant delay reduces to an MDP with perfect state information once the state is augmented with the pending action history, which in the inventory setting yields the pipeline vector of outstanding orders placed during the lead time interval. Much of the delayed MDP literature is concerned with avoiding this augmentation, on the grounds that a high-dimensional state space is prohibitive for tabular methods and planning \citep{walsh2007planning,derman2021acting,nath2021revisiting,liotet2023delays}. Model-based approaches therefore estimate the latent present state from delayed observations
\citep{walsh2007planning,derman2021acting,liotet2023delays,karamzade2024reinforcement}. Memoryless methods such as dSARSA and dQ-learning condition on the most recent observation and accept the resulting loss of optimality in exchange for lower sample complexity \citep{schuitema2010control}. Recurrent architectures maintain an internal memory that summarizes the delayed dependencies \citep{bakker2001reinforcement,wierstra2007solving,hausknecht2015deep,ni2021recurrent}. Random delays have received particular attention. \citet{nath2021revisiting} introduce the delay-resolved deep $Q$-network algorithm, and \citet{bouteiller2020reinforcement} propose a delay-correcting actor-critic method that converts off-policy trajectory fragments into on-policy ones by partial resampling.

\paragraph{Temporal Credit Assignment.}
The difficulty of distributing credit for a delayed outcome among the decisions that preceded it was described early on by \citet{minsky1961steps} and has remained a central theme of reinforcement learning research since \citep{pignatelli2023survey}. Standard policy gradient methods such as REINFORCE \citep{williams1992simple} or algorithms rooted in TD learning \citep{sutton1984temporal} attribute rewards to past actions based primarily on temporal contiguity as a proxy for causality, using exponentially discounted returns as credit signals. While this premise is reasonable where the influence of an action dissipates gradually, it 
leads to high-variance gradient estimates when rewards are weakly or distantly related to past actions \citep{pignatelli2023survey}.

Early attempts to improve long-range credit assignment focused on eligibility traces, which maintain a decaying memory of previously visited state-action pairs and propagate learning signals backward through time \citep{klopf1972brain,sutton1988learning,singh1996reinforcement}. Generalized advantage estimation (GAE) \citep{schulman2015high} imports the same mechanism into policy gradient methods. These methods provide a compromise between Monte Carlo and TD learning by controlling the extent of bootstrapping and temporal credit propagation.

More recent work has sought to move beyond temporal proximity as a proxy for causality. \citet{xu2018meta} adapt parameters such as the discount factor and bootstrapping coefficient online by meta-gradient descent, dynamically adjusting how far credit should propagate through time. \citet{white2016greedy} adapt the trace parameter to the state, which is also the form the schedule of \Cref{sec:estimator} takes. Ours is derived in closed form from the transition structure rather than learned, so it requires neither tuning nor an outer optimization loop. 

Another line of research treats credit assignment as a return redistribution problem \citep{liu2019sequence,raposo2021synthetic}.
\citet{hung2019optimizing} transport value from a future reward directly to the remote action responsible for it by means of an attentional memory mechanism. Hindsight Credit Assignment \citep{harutyunyan2019hindsight} evaluates the relevance of past decisions to future outcomes through importance-sampling-based reward reweighting. \citet{arjona2019rudder} train recurrent return predictors and redistribute rewards so that the expected future reward is driven toward zero. While powerful, these methods require learning additional predictive or causal models, introducing extra estimation error and computational complexity.

\paragraph{Reinforcement Learning for Inventory Control with Lead Times.}
Existing reinforcement learning approaches to inventory control can largely be categorized by how they represent lead time information. The most common approach augments the state with the outstanding orders and applies standard RL algorithms directly \citep{gijsbrechts2022can,meisheri2022learning,oroojlooyjadid2022deep}. A second line of work replaces the explicit pipeline representation with learned memory, using recurrent policies whose hidden state acts as a belief representation over delayed order effects \citep{wierstra2007solving,ni2021recurrent,bottcher2023control}. Another line of work exploits the fact that the inventory dynamics are largely deterministic conditional on the realizations of exogenous processes, such as demand and replenishment lead times. This structure has motivated model-based and differentiable optimization approaches that incorporate inventory dynamics directly into policy optimization \citep{temizoz2025deep,xie2026deepstock}. \citet{madeka2022deep} propose DirectBackprop, which constructs a differentiable inventory simulator and computes gradients directly through the inventory dynamics. By evaluating counterfactual trajectories under infinitesimal policy perturbations, the method obtains low-variance gradient estimates and significantly improves sample efficiency. Extending this idea, \citet{alvo2023deep} introduce Hindsight Differentiable Policy Optimization (HDPO), which uses pathwise gradients derived from offline counterfactual simulations to optimize inventory policies.
Other works characterize inventory systems as input-driven or exogenous MDPs, formalizing that uncertainty arises primarily from external demand processes rather than endogenous state transitions. This structure enables the use of counterfactual reasoning and hindsight-based estimators that evaluate alternative ordering decisions under identical demand realizations. Such methods can substantially improve policy evaluation and sample efficiency compared with conventional RL methods \citep{dietterich2018discovering,mao2018variance,yuan2021marrying,sinclair2023hindsight,wan2024exploiting,gong2024bandits,chen2025managing,zhang2025information,amiri2026non}.

\paragraph{Positioning of This Paper.}
Differentiable-simulator methods use the balance equations to differentiate through the trajectory, which requires a simulator, uncensored demand samples to drive it, and a pathwise-differentiable policy. Where those requirements are met, the resulting estimators are typically of lower variance than score function estimators and are the natural choice. We use the balance equations only to set the weights of a score function estimator and never to differentiate through the dynamics, so the estimator remains applicable when only censored sales are observed. Relative to the return-redistribution and hindsight literature, the redistribution here is derived rather than learned, so it introduces no auxiliary estimation problem beyond the critic that a bootstrapped or baselined policy gradient method would use in any case. The adaptive-trace methods obtain a state-dependent trace parameter from an outer optimization loop, whereas ours is given in closed form. Relative to state augmentation followed by off-the-shelf reinforcement learning, we retain the augmented state and change only the credit assignment mechanism.

%% file: sections/3_background.tex
\section{Preliminaries} \label{sec:background}

\paragraph{Technical Notation.} 
Throughout this paper, we use ${[\cdot]^+ \coloneqq \max \{ \cdot, 0 \}}$. Empty sums are set to zero and empty products to one. For a random vector $Z$ we write $\Var{Z} \coloneqq \operatorname{tr}\left(\operatorname{Cov}(Z,Z)\right) =\E[\norm{Z}^2]-\norm{\E [Z]}^2$.

\subsection{Lost-Sales Inventory System with Lead Time} \label{sec:inventory_model}
We consider a periodic-review lost-sales inventory system with a deterministic lead time ${L \geq 1}$. In each period $t$, the decision maker observes the on-hand inventory after replenishment, $I_t$, alongside the ordered sequence of outstanding replenishment orders ${A_{t-L+1}, \dots , A_{t-1}}$. The state vector at time $t$ is
\begin{equation} \label{eq:state}
    S_t = \left(I_t,\, A_{t-L+1}, \dots, A_{t-1}\right),
\end{equation}
with the convention $A_t = 0$ for $t \leq 0$. For $L = 1$ the pipeline component is empty and the state reduces to the scalar $S_t = I_t$. Based on this, the decision maker selects a non-negative order quantity $A_t$. 
We impose a capacity $U$ on the inventory position $P_t \coloneqq I_t + \sum_{i=1}^{L-1} A_{t-i}$, such that the admissible action set $\mathcal{A}$ is state-dependent and
\begin{equation} \label{eq:action_set}
    A_t \in \mathcal{A}(S_t) = \left[0, U - P_t\right] .
\end{equation}
Where a physical storage or supply limit exists, \Cref{eq:action_set} models it directly. Otherwise $U$ may be chosen as a conservative upper bound, which restricts the policy class only negligibly since the optimal policy never raises the inventory position above a finite level, while ensuring that the observable cost, and hence the reward defined below, remains bounded.

Following the ordering decision, a non-negative and i.i.d. demand $D_t$ is realized from an unknown continuous distribution $F$, and the subsequent order $A_{t-L+1}$ arrives. We write
\[
    E_t \coloneqq \left[ I_t - D_t\right]^+ = I_t - \min \{I_t,D_t \}
\]
for the leftover inventory after demand in period~$t$. The system's underlying inventory dynamics evolve according to 
\begin{equation} \label{eq:state_transition}
    S_{t+1} = \left([I_t - D_t]^+ + A_{t-L+1}, A_{t-L+2}, \dots , A_t\right).
\end{equation}
Demand that exceeds available inventory, $[D_t - I_t]^+$, is lost and censored. Only the sales, ${\min\{I_t, D_t\}}$, are observed.
The constraint \eqref{eq:action_set} is self-consistent under these dynamics. The inventory position satisfies the recursion
\[
    P_{t+1} = P_t - \min\{I_t, D_t\} + A_t \leq P_t + A_t \leq U ,
\]
so that an initial condition $P_1 \leq U$ implies $I_t \leq P_t \leq U$ for all $t$.

\paragraph{Objective.}
The objective is to minimize the expected cumulative holding and lost-sales cost over the planning horizon by appropriately choosing the replenishment quantities. Understocking incurs a lost-sales penalty with positive parameter~$b$, while leftover inventory incurs holding costs with positive parameter~$h$. Since, due to demand censoring, the lost-sales cost is not observable, following \cite{agrawal2022learning} we define the observable cost incurred in period~$t$ via
\begin{equation} \label{eq:pseudo_cost_function}
    C_t = h \cdot [I_t - D_t]^+ + b \cdot [D_t - I_t]^+ - b D_t = h \cdot [I_t - D_t]^+ - b \cdot \min\{I_t, D_t\}.
\end{equation}

Since demand is independent across periods, this problem defines a Markov decision process. Importantly, the cost $C_t$, and hence the reward below, is a function of $(I_t,D_t)$ only and does not depend on the current action $A_t$.
Furthermore, because $I_t \leq U$, both $[I_t - D_t]^+$ and $\min\{I_t, D_t\}$ lie in $[0, U]$, so that \Cref{eq:pseudo_cost_function} yields
\[
    C_{\min} \coloneqq -bU \leq C_t \leq hU \eqqcolon C_{\max}
\]
and each bound is attained (with $D_t=0$ and $I_t=U$ for $C_{\max}$ and $D_t \geq I_t = U$ for $C_{\min}$). We therefore define the normalized reward
\begin{equation} \label{eq:reward_function}
    R_t \coloneqq \frac{C_{\max} - C_t}{C_{\max} - C_{\min}} = \frac{h\left(U -  [I_t - D_t]^+\right) + b \cdot \min\{I_t, D_t\}}{(h+b)U} \in [0,1].
\end{equation}
The observable cost in \Cref{eq:pseudo_cost_function} differs from the sum of holding and lost-sales cost only by the additive term $-bD_t$, which is independent of the replenishment policy. The reward \eqref{eq:reward_function} is in turn a positive affine transformation of $-C_t$ with constant coefficients. Consequently, maximizing the expected cumulative reward is equivalent to minimizing the expected cumulative holding and lost-sales cost. 
Beyond numerical stability, it is the sign-definiteness of $R_t$ that is exploited in \Cref{sec:estimator,sec:theory} to establish a variance reduction guarantee for the delay-aware gradient estimator.

\paragraph{Pathwise Derivatives.}
In the following, we differentiate the inventory trajectory with respect to an order quantity. Throughout, pathwise derivatives with respect to $A_t$ are taken along the dynamics in \Cref{eq:state_transition} with the demand realizations $D_t,D_{t+1},\dots$ and all subsequent orders $A_{t+1},A_{t+2},\dots$ held fixed. We write $\pd$ for this operator to distinguish it from a total derivative. The reasoning behind this is that $A_t$ is a component of $S_{t+1},\dots,S_{t+L-1}$, so future orders respond to it through the policy, and under the capacity constraint \eqref{eq:action_set} a larger $A_t$ also tightens the admissible set in later periods. The operator $\pd$ deliberately isolates the direct inventory-mediated pathway and excludes both the policy-mediated and the capacity-mediated one. 
For a vector the operator is understood componentwise. Thus for any period $u$, the expression $\pd S_u/\partial A_t$ denotes the vector whose entries are the pathwise derivatives of the $L$ components of $S_u$ in \Cref{eq:state}, and the statement $\pd S_u/\partial A_t = 0$ means that every one of those entries vanishes.

\subsection{Policy Gradient Estimation} \label{sec:policy_gradient}

\paragraph{Policy.}
Let $\pi_{\theta}\left(a \mid s\right)$ denote a stochastic policy parameterized by $\theta$, specifying a conditional density over order quantities $a \in \mathcal{A}(s)$ given the state $s$, and write
\begin{equation} \label{eq:score_function}
    \psi_t \coloneqq \nabla_{\theta} \log \pi_{\theta} (A_t \mid S_t)
\end{equation}
for the score in period~$t$. 
Our results hold for any policy class whose support respects the state-dependent capacity constraint \eqref{eq:action_set}. Specifically, for every state $s$, the policy $\pi_{\theta}(\,\cdot \mid s)$ must be supported in $\mathcal{A}(s)$ and differentiable in $\theta$ with $\sup_{t\ge1}\E[\norm{\psi_t}^2] < \infty$ and such that differentiation under the integral sign is permissible, so that $\E[\psi_t \mid S_t]=0$. Where $\mathcal{A}(s) = \{0\}$, i.e., $P_t = U$, we set $\psi_t=0$. We write
\[
    \Psi \coloneqq \sup_{t\ge1}\E\left[\lVert\psi_t\rVert\right]
\]
for the uniform bound on the expected score norm, which is finite by the assumption ${\sup_{t\ge1}\E[\norm{\psi_t}^{2}]<\infty}$ together with the Cauchy--Schwarz inequality. The concrete policy parameterization used in the experiments is deferred to \Cref{app:experiments}.

\paragraph{Filtration.}
We write
\[
    \mathcal{G}_u \coloneqq \sigma\big(S_1, A_1, D_1, \dots, A_u, D_u\big)
\]
for the $\sigma$-algebra generated by the history, including uncensored demand, at the end of period $u$, so that $S_{u+1}$, $E_u \coloneqq [I_u-D_u]^+$ and $R_u$ are $\mathcal{G}_u$-measurable and $\psi_t$ is $\mathcal{G}_t$-measurable. All stopping times below are stopping times with respect to $\{\mathcal{G}_u\}_{u\ge1}$.

\paragraph{Objective.}
The objective is to find parameters $\theta$ maximizing the expected infinite-horizon discounted return
\begin{equation} \label{eq:objective}
    J(\theta) \coloneqq \E \bigg[ \sum_{t\geq 1} \gamma^{t-1} R_t \bigg],
\end{equation}
where $\gamma \in (0,1)$ is the discount factor. The associated value functions are given by
\[
    V^{\pi_\theta}(s) \coloneqq \mathbb{E}\Big[\sum_{k\ge0}\gamma^kR_{t+k}\;\Big|\;S_t=s\Big],
    \qquad
    Q^{\pi_\theta}(s,a) \coloneqq \mathbb{E}\Big[\sum_{k\ge0}\gamma^kR_{t+k}\;\Big|\;S_t=s,\,A_t=a\Big],
\]
which take values in $[0,(1-\gamma)^{-1}]$ because $R_t\in[0,1]$. We refer to any estimate $\hat{V}$ of the state value function $V^{\pi_{\theta}}$ as a critic, and write  $\hat{V}_w$ whenever the critic is parameterized by parameters $w$.

\paragraph{Policy Gradient Algorithms.}
We optimize \Cref{eq:objective} directly by stochastic gradient ascent. By the policy gradient theorem \citep{sutton1999policy}, the gradient can be expressed as
\begin{equation} \label{eq:policy_gradient_theorem}
    \nabla_{\theta} J(\theta) = \E \left[ \sum_{t\geq1} \gamma^{t-1} \psi_t Q^{\pi_{\theta}}(S_t, A_t) \right].
\end{equation}
In practice, the outer sum is truncated at the rollout length~$T$. Throughout this paper, we suppress the truncation residual, which is of order $\mathcal{O}(\Psi \gamma^{T-L} (1-\gamma)^{-2})$ (\Cref{lem:trunc}) and is negligible for the horizons used in \Cref{sec:experiments}. We write $\nabla_{\theta}J(\theta)$ for the truncated sum wherever no confusion arises and account for the residual explicitly in \Cref{lem:trunc}.

Since $Q^{\pi_{\theta}}$ is generally unknown, Monte Carlo policy gradient methods estimate it from sampled trajectories. We distinguish two returns from period $t$ onward, the untruncated return and its rollout-truncated counterpart,
\begin{equation} \label{eq:mc_return}
    G_t \coloneqq \sum_{k\ge0}\gamma^{k}R_{t+k},
    \qquad
    G^{(T)}_t \coloneqq \sum_{k=0}^{T-t}\gamma^{k}R_{t+k},
\end{equation}
both of which take values in $[0,(1-\gamma)^{-1}]$. The untruncated return satisfies $\E[G_t\mid S_t,A_t] = Q^{\pi_\theta}(S_t,A_t)$ under the trajectory distribution induced by $\pi_\theta$ and therefore provides an unbiased sample-based estimate of the state-action value, whereas $G^{(T)}_t$ is what a rollout of length $T$ actually delivers and underestimates $G_t$ by at most $\gamma^{T-t+1}(1-\gamma)^{-1}$ (see proof of \Cref{lem:trunc}\,(ii)).
Substituting \Cref{eq:mc_return} into \Cref{eq:policy_gradient_theorem} yields the REINFORCE estimator \citep{williams1992simple}
\begin{equation} \label{eq:mc_estimator}
    \hat{g}^{\mathrm{MC}} \coloneqq \sum_{t=1}^T \gamma^{t-1}\, \psi_t G^{(T)}_t ,
\end{equation}
which assigns the sampled return $G^{(T)}_t$ to the action $A_t$ through the score function term $\psi_t$.

\paragraph{The Return as a Credit Assignment Mechanism.}
Beyond its role in gradient estimation, the return determines how future rewards are attributed to the actions taken along a trajectory and therefore constitutes the credit assignment mechanism of a policy gradient method. Different return estimators induce different notions of action relevance and consequently lead to different bias-variance trade-offs and learning behavior.

The Monte Carlo return \eqref{eq:mc_return} attributes all subsequent rewards to the current action and uses temporal discounting to decay the contribution of rewards further in the future. Instead of explicitly identifying which future rewards the action actually caused, this estimator uses temporal proximity as a proxy for causal influence. Actions followed by high sampled returns receive positive gradient updates that increase their likelihood, while those followed by poor returns are penalized, and the strength of the signal is purely governed by discounting.
Through repeated sampling, this reward information propagates across the state space via the shared parameterization of the policy.
The effectiveness of temporal credit assignment mechanisms therefore rests on the assumption that temporal proximity provides a reasonable approximation of causal responsibility. While this assumption is often adequate in domains where actions have immediate and continuously decaying effects, it becomes inaccurate in inventory control. Here, temporal distance alone does not accurately reflect the causal influence of replenishment decisions, motivating our alternative mechanism for assigning reward credit.

%% file: sections/4_algorithm.tex
\section{Credit Assignment from the Inventory Balance Equations} \label{sec:algorithm}
This section develops our policy gradient estimator that exploits structural knowledge about delayed action effects in inventory systems. Specifically, \Cref{sec:structure} establishes two structural facts about lost-sales dynamics, which are the central properties of the inventory system used below. \Cref{sec:estimator} converts them into a single-parameter family of estimators. \Cref{sec:theory} states what the family guarantees. All proofs are in \Cref{app:proofs}, with auxiliary computations and conventions collected in \Cref{app:aux}.
 
\subsection{Two Structural Facts}\label{sec:structure}
Everything in this section follows from two properties of the state dynamics \eqref{eq:state_transition}. The first identifies the earliest period whose reward is sensitive to a given order, the second the last period whose reward is directly sensitive to it. What makes them useful is that they are essential pieces of information a generic policy gradient estimator has to learn from data and an inventory manager already has in closed form.

\subsubsection{Onset of Order Influence: The Arrival Period}
The lead time induces a deterministic action delay of exactly $L$ periods. The action $A_t$ first enters the inventory through $I_{t+L}$, and $R_{t+L}$ is the earliest reward it can influence. The following lemma makes this precise.

\begin{restatable}[Delayed onset of influence]{lemma}{ShiftLemma}\label{lem:onset}
    For every $t\ge1$ and every $k\in\{0,\dots,L-1\}$ there is a measurable map $\phi_k$, not depending on $A_t$, with $I_{t+k}=\phi_k(S_t,D_t,\dots,D_{t+k-1})$ almost surely. Consequently $R_{t+k}$ is conditionally independent of $A_t$ given $S_t$, and in particular
    \begin{equation}\label{eq:onset}
    \E\bigl[R_{t+k}\mid S_t,A_t\bigr] = \E\bigl[R_{t+k}\mid S_t\bigr],\qquad k=0,\dots,L-1 .
    \end{equation}
    Moreover $I_{t+L} = E_{t+L-1}+A_t$, so that $\pd I_{t+L}/\partial A_t=1$.
\end{restatable}
 
Because the pipeline of outstanding orders is part of the state, the delayed process is Markov and the standard score function estimator is unbiased \citep{altman1992closed}. By \Cref{lem:onset}, however, the rewards $R_t,\dots,R_{t+L-1}$ are uninformative about $A_t$, and applying the standard estimator would attribute the score $\psi_t$ to outcomes actually caused by orders placed up to $L$ periods earlier.

\subsubsection{Exhaustion of Order Influence: The First Stockout After Arrival}
Once on-hand inventory has been fully depleted, the subsequent trajectory is insensitive to how much was ordered earlier. This statement admits two forms: an exact, distributional one and a first-order, pathwise one. The exact form implies the first-order form and is strictly stronger than it, and the gap between them is what determines what an estimator may do with the affected rewards.

\begin{restatable}[Pipeline regeneration at stockouts]{lemma}{InfluenceLemma}\label{lem:regeneration}
    Let $u \ge t+L$ and suppose $E_u=0$. Then $I_{u+1}=A_{u+1-L}$ and hence
    \begin{equation*}
        S_{u+1} = \bigl(A_{u+1-L},A_{u+2-L},\dots,A_u\bigr).
    \end{equation*}
    Consequently $S_{u+1}$ is a deterministic function of the orders placed in periods $u+1-L,\dots,u$, all of which are strictly later than $t$. 
    In particular, $\sigma(S_{u+1})\subseteq\sigma(A_{u+1-L},\dots,A_u)$ and $\pd S_{u+1}/\partial A_t=0$.
\end{restatable}
 
\Cref{lem:regeneration} identifies stockouts as regeneration epochs of the pipeline after which the system is $L$ periods deep.
Importantly, the statement is conditional on the event $\{E_u=0\}$, which is itself influenced by $A_t$ for $t \leq u - L$. Moreover, $A_t$ still reaches $S_{u+1}$ indirectly, through the intervening orders $A_{t+1},\dots,A_u$, and it does so along two pathways. It is a pipeline component of $S_{t+1},\dots,S_{t+L-1}$ and enters $I_{t+L}$ through its arrival, so the policy conditions on it, and by \Cref{eq:action_set} a larger order at $t$ also tightens the admissible sets of the intervening periods. The operator $\pd$ excludes both pathways by construction, so $\pd S_{u+1}/\partial A_t=0$ is a first-order statement about the inventory-mediated channel and not an independence statement. 
 
The first-order form of the statement in \Cref{lem:regeneration} is obtained by differentiating the balance equations.

\begin{restatable}[Exhaustion of influence at the first post-arrival stockout]{proposition}{InfluenceTraceProposition}\label{prop:trace}
Define the first stockout at or after the arrival period of the order placed at $t$ by $\tau_t \coloneqq \min\{j\ge t+L : E_j=0\}$, with $\tau_t=\infty$ if no such period exists, and $N_t\coloneqq\tau_t-(t+L)+1$. Then, almost surely,
\begin{equation}\label{eq:trace}
    \Phi_{t,k}\coloneqq\frac{\pd I_{t+k}}{\partial A_t} =
    \begin{cases}
        0, & k<L,\\[2pt]
        \displaystyle\prod_{j=L}^{k-1}\ind\{E_{t+j}>0\}, & k\ge L,
    \end{cases}
    \qquad\text{and}\qquad
    \Phi_{t,k}=\ind\{L\le k\le\tau_t-t\},
\end{equation}
with the empty product equal to one, so that $\Phi_{t,L}=1$ and $N_t\ge1$. Furthermore
\begin{equation}\label{eq:chain}
    \frac{\pd R_{t+k}}{\partial A_t} = \Phi_{t,k}\cdot\frac{\partial R_{t+k}}{\partial I_{t+k}},
    \qquad
    \frac{\partial R_u}{\partial I_u} = \frac{b\,\ind\{I_u<D_u\}-h\,\ind\{I_u>D_u\}}{(h+b)U},
\end{equation}
and $\tau_t$ is a $\{\mathcal{G}_u\}$-stopping time whose value is observable under demand censoring.
\end{restatable} 
We refer to $N_t$ as the length of the direct influence window, which counts the periods in which the trajectory is still sensitive to $A_t$ in the sense of the pathwise derivative $\pd$, from the arrival period through the first subsequent stockout. 
The sensitivity $\Phi_{t,k}$ equals one from the arrival period onward and switches to zero after the first post-arrival stockout, never to return.~\footnote{At $I_j=D_j$ the subdifferential of $[\,\cdot\,]^+$ is $[0,1]$ and we select $0$. Cutting credit at an exact tie is the selection consistent with \Cref{lem:regeneration}, under which a period ending with $E_j=0$ regenerates the pipeline. Under continuous demand the event is null and no result depends on the selection.} Direct sensitivity is therefore lost after $\tau_t$. For a fixed demand path larger orders lead to a longer influence window, because more inventory must be depleted before the effect vanishes.
Note further that the product in \Cref{eq:trace} starts at $j=L$. A stockout in any of the periods $t,\dots,t+L-1$ therefore leaves the sensitivity to $A_t$ intact, because $I_{t+L}=E_{t+L-1}+A_t$ holds whether or not $E_{t+L-1}=0$. The arriving order lands in full regardless of what happened while it was in the pipeline. Only stockouts at or after the arrival period remove sensitivity.

\subsubsection{Why Influence Exhaustion Does Not License Deletion}\label{sec:deletion}
The construction that \Cref{prop:trace} immediately suggests is to delete the reward terms that $\Phi_{t,k}$ in \Cref{eq:trace} annihilates, forming the masked return $\sum_{k\ge L}\gamma^{k}\Phi_{t,k} R_{t+k}$, that is, the discounted reward stream from the arrival period up to and including the first subsequent stockout. We do not use this construction, because in a score function estimator the deleted terms are neither zero in expectation nor conditionally independent of $A_t$, since the window $N_t$ is itself a function of $A_t$. The resulting estimator is biased, and the bias is the entire discarded continuation value. 
\Cref{thm:unbiased}\,(iii) in \Cref{sec:theory} makes this exact.
 
The right conclusion to draw from \Cref{lem:regeneration,prop:trace} is therefore not that the later rewards can be dropped, but that they no longer need to be sampled. Once the pipeline has regenerated, \Cref{lem:regeneration} says the continuation depends on $A_t$ through nothing but the intervening orders, so its conditional expectation given the trajectory up to that point is already the best available summary of it, and replacing the realized rewards by that expectation changes nothing in the mean while removing their sampling noise. Replacing rather than deleting is bootstrapping, and what the balance equations contribute is the epoch at which to do it.

\subsection{The BEPG($\lambda$) Algorithm} \label{sec:estimator} 
Both structural facts take the form of a rule for which realized rewards to use to credit an action. Drawing from these observations, we define a family of policy gradient estimators that controls where the return starts, and where it stops relying on realized rewards.
 
\begin{definition}[Delay-aware return shift] \label{def:shift}
    Decompose $G_t=\Gpre_t+\Gshift_t$ with
    \begin{equation}\label{eq:decomposition}
        \Gpre_t\coloneqq\sum_{k=0}^{L-1}\gamma^{k}R_{t+k}
        \quad \text{and} \quad
        \Gshift_t\coloneqq\sum_{k\geq L}\gamma^{k}R_{t+k}=\gamma^{L}G_{t+L},
    \end{equation}
    and define the shifted estimator
    \[
        \gshift\coloneqq\sum_{t=1}^{T-L}\gamma^{t-1}\psi_t\Gshift_t .
    \]
\end{definition}
 
The score $\psi_t$ remains evaluated at the decision time $t$, while the return is accumulated from $t+L$ onward, aligning the credit signal with the first period in which $A_t$ affects the system. Note that the factor $\gamma^{L}$ is retained inside $\Gshift_t$ so that the resulting estimator is unbiased without rescaling.
Moreover, the sum defining $\Gshift_t$ in \Cref{eq:decomposition} is the untruncated one, so that $\Gpre_t$ and $\Gshift_t$ add up to $G_t$ and $\Gshift_t$ inherits the conditional-expectation identity of \Cref{eq:mc_return}. A rollout of length $T$ delivers instead the truncated sum $\sum_{k=L}^{T-t}\gamma^{k}R_{t+k}$, which by the argument of \Cref{lem:trunc}\,(ii) shifts the estimator by at most $\Psi T\gamma^{T}(1-\gamma)^{-1}$ in norm.

\Cref{def:shift} uses the first structural fact (\Cref{lem:onset}) only. It moves the start of the return to the arrival period, but from there on it relies on realized rewards for the entire remainder of the rollout. The next definition keeps the shift and replaces the reward stream beyond an adapted stopping rule by a value estimate, with a single scalar $\lambda$ governing how sharply the rule takes effect. This is a strict generalization, since at $\lambda=1$ the rule never triggers and the shifted return of \Cref{def:shift} is recovered up to bootstrapping at the rollout boundary.

\begin{definition}[Structurally bootstrapped return] \label{def:bootstrap}
    Fix $\lambda \in [0,1]$ and set
    \begin{equation}\label{eq:lambda-s}
        \lambda_u \coloneqq 1-(1-\lambda)\ind\{E_u=0\}=
        \begin{cases}1,& E_u>0,\\ \lambda,& E_u=0.\end{cases}
    \end{equation}
    Given a value estimate $\hat V$, define the backward recursion
    \begin{equation}\label{eq:H-recursion}
        \Gl_u \coloneqq R_u+\gamma\bigl[\lambda_u \Gl_{u+1}+(1-\lambda_u)\hat V(S_{u+1})\bigr],
        \qquad \Gl_{T+1}\coloneqq\hat V(S_{T+1}),
    \end{equation}
    and the return and policy gradient estimator
    \begin{equation}\label{eq:ginfl}
        \Gboot_t\coloneqq\gamma^{L} \Gl_{t+L},
        \qquad
        \gboot\coloneqq\sum_{t=1}^{T-L}\gamma^{t-1}\psi_t\Gboot_t .
\end{equation}
\end{definition}
We refer to the family of algorithms resulting from the return in \Cref{def:bootstrap} as Balance Equation Policy Gradient (\BEPG).
The family contains the configurations of interest listed in \Cref{tab:configs}. At $\lambda=1$ the recursion never bootstraps inside the rollout and $\Gboot_t=\Gshift_t$. At $\lambda=0$ the recursion bootstraps at the first stockout at or after the arrival period and, writing $m_t\coloneqq\min\{\tau_t,T\}$,
\begin{equation}\label{eq:forward-form}
    \Gboot_t = \sum_{u=t+L}^{m_t}\gamma^{u-t}R_u + \gamma^{m_t+1-t}\hat V(S_{m_t+1}).
\end{equation}

\begin{table}[t]
\caption{Selected configurations of \BEPG. All share the delay-aware shift and differ only in how bootstrapping after the first post-arrival stockout is performed. The parameter $\lambda$ sets how much of the reward stream is retained past a stockout, and $\hat{V}$ determines what replaces the part that is not.}
\label{tab:configs}
\centering
\small
\begin{tabular}{llll}
\toprule
Configuration & $\lambda$ & $\hat V$ & Description \\
\midrule
\BEPGL{1} & $1$ & --- & shift only; no bootstrapping inside the rollout \\
\BEPGL{0} & $0$ & learned critic & bootstrapping at the first post-arrival stockout \\
\BEPGL{0}-const & $0$ & scalar running average & critic-free \\
\BEPGL{0}-null & $0$ & $\equiv0$ & hard truncation; biased by \Cref{thm:unbiased}\,(iii) \\
\BEPG & $(0,1)$ & learned critic & intermediate settings \\
\bottomrule
\end{tabular}
\end{table}

To keep the estimator critic-free, \BEPGL{0}-const replaces the value estimate $\hat V_w$ by a scalar running average of realized post-stockout returns and drops the critic update, and \BEPGL{0}-null sets $\hat V_w\equiv0$. The latter is not proposed as a method. It is exactly the multiplicative masking construction of \Cref{sec:deletion}, that is, the estimator obtained by deleting the rewards that \Cref{eq:trace} annihilates.

It is worth noting that the recursion \eqref{eq:H-recursion} is an eligibility trace whose decay factor at period~$u$ is $\gamma\lambda_u$, equal to $\gamma$ while inventory is positive and to $\gamma\lambda$ at a stockout. Unrolled, it computes a variant of a $\lambda$-return whose parameter is a function of the transition rather than a constant, as \Cref{eq:forward-form} shows for $\lambda = 0$ and \Cref{lem:expansion} shows in general.

\paragraph{Implementation.}
The procedure is summarized in \Cref{alg:itpg}. The recursion \eqref{eq:H-recursion} is evaluated once per rollout, so every return of an episode is available from a single backward pass in $\mathcal{O}(T)$ time and memory, in contrast to the $\mathcal{O}(T^{2})$ cost of evaluating \Cref{eq:forward-form} separately for each $t$. 
The $\lambda$ schedule itself requires no estimation. The event $\{E_u = 0\}$ is observable under demand censoring, so $\lambda_u$ takes one of the two values $1$ and $\lambda$ and is known at the time the pass is made. 
Since $T$ is trivially a stopping time and $\tau_t$ is one by \Cref{prop:trace}, so is $m_t$. The rollout boundary is thus handled by the same mechanism as a stockout, and no transitions need to be discarded.

\begin{algorithm}[t]
\caption{\BEPG: Balance Equation Policy Gradient}
\label{alg:itpg}
\begin{algorithmic}[1]
\Require Lead time $L$, discount $\gamma$, bootstrapping parameter $\lambda$, rollout length $T$, step sizes $\alpha_\theta,\alpha_w$
\State Initialize policy parameters $\theta$ and value parameters $w$
\While{not converged}
  \State Generate a rollout $(S_1,A_1,R_1,\dots,S_T,A_T,R_T,S_{T+1})$ under $\pi_\theta$, recording $(E_1,\dots,E_T)$
  \State $\Gl_{T+1}\gets\hat V_w(S_{T+1})$
  \For{$u=T,T-1,\dots,1$}
    \State $\lambda_u \gets 1$ if $E_u>0$, else $\lambda$ 
    \State $\Gl_u \gets R_u+\gamma\bigl[\lambda_u \Gl_{u+1}+(1-\lambda_u)\hat V_w(S_{u+1})\bigr]$
  \EndFor
  \For{$t = 1,\dots,T-L$}
    \State $\Gboot_t \gets \gamma^{L} \Gl_{t+L}$
    \State $\gboot_t \gets \gamma^{t-1}\psi_t\Gboot_t$
  \EndFor
  \State $\theta \gets \theta+\alpha_\theta\sum_{t=1}^{T-L}\gboot_t$
  \State $w \gets w+\alpha_w \sum_{u=1}^{T}\bigl( \Gl_u - \hat V_w(S_u)\bigr) \nabla_w \hat V_w(S_u)$
\EndWhile
\end{algorithmic}
\end{algorithm}

\subsection{Theoretical Guarantees}\label{sec:theory}
The \BEPG family modifies the Monte Carlo return in two steps, and each step carries its own guarantees, which we make precise below. 

\begin{restatable}[Unbiasedness]{theorem}{UnbiasednessTheorem}\label{thm:unbiased}
    Let $\{\lambda_u\}_{u\ge1}$ be any $[0,1]$-valued sequence such that $\lambda_u$ is $\mathcal{G}_u$-measurable. Then the following hold.
    \begin{enumerate}[label=(\roman*),leftmargin=2.2em]
    \item \emph{(Shift.)} For every $t$, we have $\E[\psi_t\Gpre_t]=0$ and hence 
    \[
        \E[\psi_t\Gshift_t]=\E[\psi_tQ^{\pi_\theta}(S_t,A_t)]\quad \text{and}\quad \E[\gshift]=\nabla_\theta J(\theta).
    \]
    \item \emph{(Bootstrap.)} If $\hat V=V^{\pi_\theta}$, then for every $t\le T-L$,
    \begin{equation*}
        \E\bigl[\psi_t\Gboot_t\bigr]=\E\bigl[\psi_t\Gshift_t\bigr]=\E\bigl[\psi_t Q^{\pi_\theta}(S_t,A_t)\bigr]\quad \text{and}\quad \E[\gboot]=\nabla_\theta J(\theta).
    \end{equation*}
    \item \emph{(Truncation is biased.)} For $\lambda=0$ and $\hat V\equiv0$,
    \begin{equation*}
        \E\bigl[\gboot\bigr]-\nabla_\theta J(\theta) = -\sum_{t=1}^{T-L}\gamma^{t-1}\,\E\Bigl[\psi_t\,\gamma^{m_t+1-t}V^{\pi_\theta}(S_{m_t+1})\Bigr],
    \end{equation*}
    so the bias is exactly the credit-weighted continuation value the estimator discards, which is upper bounded in norm by $\Psi \gamma^{L+1}(1-\gamma)^{-2}$.
    \end{enumerate}
\end{restatable}
Part~(i) is \Cref{lem:onset} together with $\E[\psi_t\mid S_t]=0$. It says that the rewards of the $L$ periods before the order arrives carry no information about it, so dropping them from the return costs nothing in expectation, and the shift does not introduce a bias-variance trade-off. 
Part~(ii) rests on the observation that the difference $\Gl_u-G_u$ is a weighted sum of the value-prediction errors $V^{\pi_\theta}(S_{u'+1})-G_{u'+1}$, each of which is a martingale difference with respect to $\mathcal{G}_{u'}$, with weights that are themselves $\mathcal{G}_{u'}$-measurable. Since every such $u'$ satisfies $u'\ge t+L>t$ while $\psi_t$ is $\mathcal{G}_t$-measurable, every term vanishes in expectation. 
Part~(iii) concerns the construction of \Cref{sec:deletion}, concretely the variant \BEPGL{0}-null in \Cref{tab:configs}. Deleting the discounted reward stream past $m_t$ costs exactly the credit-weighted continuation value at that epoch. It does not vanish in expectation because the epoch $m_t$ is itself a function of $A_t$. The bias is bounded in norm by $\Psi \gamma^{L+1}(1-\gamma)^{-2}$, whereas the norm of the gradient $\nabla_\theta J(\theta)$ itself is of order $\Psi (1-\gamma)^{-2}$ by \Cref{lem:trunc}~(iii), so the two differ only by the factor $\gamma^{L+1}$. Under the discount convention in \Cref{sec:experiments} that factor is close to one, and the discarded term is therefore comparable to the gradient rather than a second-order correction.

Unbiasedness alone does not justify the choice of the modified estimator, since the Monte Carlo estimator is unbiased too. What the shift buys is a smaller spread around the mean, and the next theorem quantifies it.

\begin{restatable}[Variance]{theorem}{VarianceTheorem}\label{thm:variance}
    Fix $t\le T-L$. Then the following hold.
    \begin{enumerate}[label=(\roman*),leftmargin=2.2em]
    \item \emph{(Shift.)} We have that
    \begin{equation}\label{eq:var-shift}
        \Var{\psi_t G_t}-\Var{\psi_t\Gshift_t} = \E\bigl[\lVert \psi_t\rVert^{2}\Gpre_t\bigl(\Gpre_t+2\Gshift_t\bigr)\bigr].
    \end{equation}
    Since $R_u \ge 0$ for all $u$, the right-hand side is non-negative, and strictly positive whenever $\Pr[\lVert \psi_t\rVert \Gpre_t \neq 0] > 0$. If moreover there is an $r>0$ with
    \[
        \E\left[ R_{t+k}\mid S_t, A_t \right] \geq r\quad \text{almost surely for } k=0,\dots , L-1,
    \]
    then
    \begin{equation}\label{eq:var-shift-lower}
        \Var{\psi_t G_t}-\Var{\psi_t \Gshift_t}\;\ge\;r^{2}\Bigl(\frac{1-\gamma^{L}}{1-\gamma}\Bigr)^{2}\E\bigl[\lVert \psi_t\rVert^{2}\bigr].
    \end{equation}
    \item \emph{(Bootstrap is a Rao--Blackwellization.)} Let $\hat V=V^{\pi_\theta}$, let $\rho$ be any $\{\mathcal{G}_u\}$-stopping time with $\rho\ge t+L$, and let $\Gboot_t(\rho)$ denote \Cref{eq:forward-form} with $m_t$ replaced by $\rho$, with the convention $\Gboot_t(\infty) = \Gshift_t$ on the event $\{\rho = \infty\}$. Then
    \begin{equation}\label{eq:rao-blackwell}
        \Gboot_t(\rho)=\E\bigl[\Gshift_t\mid\mathcal{G}_\rho\bigr]\quad\text{almost surely},
    \end{equation}
    and consequently
    \begin{equation*}
        \E\bigl[\lVert \psi_t\Gboot_t(\rho)\rVert^{2}\bigr]\le\E\bigl[\lVert \psi_t\Gshift_t\rVert^{2}\bigr]\quad \text{and}\quad 
        \Var{\psi_t\Gboot_t(\rho)} \leq \Var{\psi_t \Gshift_t },
    \end{equation*}
    with equality if and only if $\Gshift_t=\Gboot_t(\rho)$ almost surely on $\{\norm{\psi_t} > 0\}$.
    \item \emph{(Monotonicity in the bootstrapping time.)} Under the hypotheses of (ii), if $\rho\le\rho'$ are stopping times with $\rho\ge t+L$, then $\Var{\psi_t\Gboot_t(\rho)}\le\Var{\psi_t\Gboot_t(\rho')}$.
    \end{enumerate}
\end{restatable}
 
Part~(i) states that the guaranteed variance reduction is quadratic in the effective length ${(1-\gamma^{L})/(1-\gamma)}$ of the discarded block and therefore grows with the lead time. The hypothesis of \Cref{eq:var-shift-lower} asks that the expected reward in each pre-arrival period be bounded away from zero. Rearranging \Cref{eq:reward_function} gives
\[
    R_t=\frac{h\,(U-I_t)}{(h+b)U}+\frac{\min\{I_t,D_t\}}{U}.
\]
If $I_t \le D_t$, then $R_t = (hU + bI_t)/((h+b)U) \ge h/(h+b)$, and if $I_t > D_t$, then $R_t \ge D_t/U$ because $I_t \le U$. Hence $R_t \ge \min\{h/(h+b),\, D_t/U\}$ in every period. Since $D_{t+k}$ is independent
of $(S_t, A_t)$, the hypothesis of \Cref{eq:var-shift-lower} holds for every policy with $r \coloneqq \mathbb{E}\bigl[\min\{h/(h+b),\, D/U\}\bigr]$, which is positive unless demand is zero almost surely.

Part~(ii) is the reason we bootstrap rather than subtract or truncate. \Cref{eq:rao-blackwell} says that, with an exact critic, the bootstrapped return is the conditional expectation of the shifted return given the information available at the bootstrapping epoch. What is removed is the conditional variance of the tail given that information, and what is kept is its conditional mean, which is why the mean of the estimator is untouched by \Cref{thm:unbiased}\,(ii) while the second moment can only fall.

Part~(iii) confirms the intuition that with an exact value function, earlier bootstrapping is always better. Variance decreases monotonically as the bootstrapping time moves toward the arrival period, and the extreme choice $\rho = t+L$ minimizes it.
With a learned critic, however, every bootstrapping epoch also exposes the estimator to the critic error at $S_{\rho+1}$. At $\rho = t+L$ this state still depends on $A_t$ through the on-hand inventory, so the critic error is correlated with the score. At the first post-arrival stockout the pipeline has regenerated (\Cref{lem:regeneration}), so the state no longer depends on $A_t$ through the inventory, and the critic error is only indirectly correlated with the score. This is why \BEPG bootstraps at $\tau_t$ rather than at the arrival period. \Cref{sec:results} shows that this choice keeps the bias undetectable, whereas constant traces, which bootstrap in every period, are detectably biased on several instances.

Moreover, note that the effect of the return modification depends on how much of the delay structure the critic has already absorbed. A well-fitted critic that observes the full pipeline propagates the effect of $A_t$ through $S_{t+1}$ on its own, so in that regime the shift and the critic express the same information. The regimes in which the two differ are precisely the ones in which policy gradient estimates are noisiest, namely Monte Carlo returns, long effective horizons relative to the lead time, and early training, when the critic is still inaccurate. The shift delivers the delay structure exactly and at no estimation cost from the first gradient step onward, which is where a learned critic is least able to supply it.

\begin{remark}[Bootstrapping preserves the sign condition] \label{rem:sign}
    \Cref{thm:variance}\,(i) requires the returns to be one-signed, which fails to hold under baseline subtraction. If $\hat V \geq 0$, which holds for the exact value function and for any critic network with a non-negative output layer, then $\Gboot_t \geq 0$ by \Cref{eq:H-recursion}, so the sign condition $\Gpre_t\Gboot_t \geq 0$ is preserved and \Cref{eq:var-shift} continues to apply to the composition of the shift with bootstrapping. Note also that $\hat V(S_{t+L})$ is not an admissible baseline for the decision at $t$. A baseline $\beta$ is subtracted from the quantity that multiplies the score, so unbiasedness requires $\E[\psi_t\, \beta] = 0$, and since $\E[\psi_t \mid S_t] = 0$ this holds for any $\beta$ that is $\sigma(S_t)$-measurable. The order $A_t$ enters the on-hand component through the identity $I_{t+L}=E_{t+L-1}+A_t$. Hence $S_{t+L}$ is a function of $A_t$, so $\hat V(S_{t+L})$ is one as well. Consequently, $\mathbb{E}[\psi_t\hat V(S_{t+L})]$ need not vanish, and subtracting it would introduce bias.
\end{remark}
 
\begin{remark}[Term-wise versus estimator-wise variance] \label{rem:termwise}
    \Cref{thm:variance} compares the estimators summand by summand. The variance of the full estimator additionally contains the cross-covariances whose sign is not determined by \Cref{eq:var-shift}, as discussed in \Cref{app:aux} and measured in \Cref{sec:results}.
\end{remark}

%% file: sections/5_experiments.tex
\section{Numerical Experiments} \label{sec:experiments}
We evaluate the estimators developed above on a family of lost-sales instances spanning lead times, demand distributions, and cost ratios. \Cref{sec:benchmarks} specifies the algorithms compared, \Cref{sec:training_specs} the training procedure and problem instances, \Cref{sec:evaluation} the evaluation criteria, and \Cref{sec:results} the results.

\subsection{Algorithms and Benchmarks} \label{sec:benchmarks}

\paragraph{Incremental Ablation.}
The primary comparison is an ablation. All learning configurations share the policy class and training procedure of \cref{sec:training_specs} and differ only in the return used to weight the score function, so a difference between them is attributable to credit assignment and not to architecture or tuning.
We compare the following configurations without a baseline, each differing from the previous one in a single component.
\begin{itemize}[leftmargin=1.5em]
  \item \textbf{REINFORCE} \citep{williams1992simple}: the Monte Carlo estimator $\hat g^{\mathrm{MC}}$ of \Cref{eq:mc_estimator} with the return $G_t$. No structural knowledge beyond what the augmented state supplies.
  \item \textbf{BEPG(1)}: the shifted estimator $\gshift$ of \Cref{def:shift}, equivalently \Cref{def:bootstrap} at $\lambda = 1$. Adds only the delay-aware shift, so a difference from REINFORCE isolates the effect of aligning the return with the arrival period.
  \item \textbf{BEPG(0)}: the estimator $\gboot$ of \Cref{def:bootstrap} at $\lambda = 0$ with a learned critic. Adds bootstrapping at the first
  post-arrival stockout.
  \item \textbf{BEPG(0)-const}: \BEPGL{0} with $\hat V$ replaced by $\overline V$, a scalar running average of realized post-stockout returns and no function approximation. This separates the bootstrapping epoch from the value estimate. A difference from \BEPGL{1} is attributable to bootstrapping at the regeneration epoch, and a difference from \BEPGL{0} to the state dependence of the critic.
  \item \textbf{BEPG($\lambda$)}: the estimator $\gboot$ with a learned critic, run over $\lambda \in \{0, 0.5, 0.75, 0.9, 0.97, 1\}$~\footnote{The $\lambda$ grid is spaced towards one because $\lambda$ enters the estimator once per stockout, so the surviving weight is $\lambda^{n}$ with $n$ the number of stockouts per effective horizon, and a uniform grid collapses onto $\lambda = 0$ as soon as $n$ is moderate.}. The endpoints coincide with \BEPGL{0} and \BEPGL{1} and serve as consistency checks. 
\end{itemize}

\paragraph{Baselined Variants.}
The ablation ladder above omits a baseline deliberately, since the variance guarantee of \Cref{thm:variance}\,(i) rests on the non-negativity of the return, which a baseline destroys. With a one-signed return the variance of $\psi_t G_t$ is dominated by the squared level $\E[G_t]^{2}$, which bootstrapping leaves untouched, so the additional variance reduction from bootstrapping that we report in \Cref{sec:results} is small even where the learning signal improves substantially. To make that effect visible we add a further rung that falls outside the hypotheses of \Cref{thm:variance}\,(i).
\begin{itemize}[leftmargin=1.5em]
  \item \textbf{BEPG(1)-b} and \textbf{BEPG(0)-b}: the shifted and the bootstrapped estimator with a state-dependent baseline subtracted, benchmarked against \textbf{REINFORCE-b}, the Monte Carlo estimator with the analogous baseline, namely a network trained by regression on $G_t$ rather than on the shifted return.
\end{itemize}
The baseline is a second network trained by regression on the realized shifted return. Two constraints fix that choice. It must be $\sigma(S_t)$-measurable for the estimator to remain unbiased, which rules out $\hat V(S_{t+L})$ by \Cref{rem:sign}. Moreover, $\hat V(S_t)$, though admissible, is not the right predictor, because $V(S_t) = \E[\Gpre_t \mid S_t] + \E[\Gshift_t \mid S_t]$ and only the second summand multiplies the score in the shifted estimator. Subtracting $\hat V(S_t)$ would leave the pre-arrival block in the residual, which is a fraction $1 - \gamma^{L}$ of the level and precisely the part the shift removes. The baseline therefore estimates $\E[\Gshift_t \mid S_t]$, the delay-aware counterpart of a value baseline.

\paragraph{Benchmarks.}
We compare against three groups of reference policies, distinguished by what they are allowed to observe and to assume. \Cref{tab:information} summarizes this.
\begin{itemize}[leftmargin=1.5em]
  \item \emph{Learning references under the same observation model.}  
    A \textbf{memoryless} variant uses the Monte Carlo return but conditions only on the on-hand inventory $I_t$, discarding the outstanding orders. Compared with REINFORCE, it separates the value of state augmentation from that of the estimator. The memoryless class cannot learn an optimal policy, but its input is one-dimensional rather than $L$-dimensional. We therefore expect the penalty for discarding the pipeline to shrink with the lead time.
    \textbf{GAE} \citep{schulman2015high} on the augmented state is the conventional reference for credit assignment. Its $\lambda$-return applies bootstrapping at every period, whereas \Cref{def:bootstrap} applies it only where the balance equations certify that influence has been exhausted.
    \item \emph{Methods with access to more information.} The \textbf{optimal policy (DP)}, computed by backward dynamic programming on a discretized state space and tractable only for $L \in \{1,2\}$, where it provides an exact optimality gap (up to discretization). 
    \item \emph{Structured heuristics, tuned offline.} \textbf{Constant-order (CO)}, a fixed order quantity in every period, and \textbf{capped base-stock (CBS)} \citep{xin2021understanding}, an order-up-to target subject to a cap on   the order quantity, both tuned by grid search on simulated cost. Despite its simplicity, CO is asymptotically optimal as $L \to \infty$ \citep{goldberg2016asymptotic}, which makes it the natural reference at the largest lead times. These two supply the cost anchors of \Cref{sec:evaluation} where dynamic programming is intractable.
\end{itemize}

Every benchmark is tuned on the criterion the study reports, namely the undiscounted average cost of \Cref{eq:avgcost}. The DP therefore runs relative value iteration for the long-run average cost rather than for a discounted cost objective.

\begin{table}[t]
\caption{Information structures of the compared methods. The third column lists what each method must know about the dynamics beyond what the augmented state supplies. The fourth column states where bootstrapping occurs. A dash indicates that no policy gradient is computed.}
\label{tab:information}
\centering
\small
\begin{tabular}{llll}
\toprule
Method & Demand observation & Structural knowledge & Bootstrapping \\
\midrule
REINFORCE, -b         & sales        & none       & no  \\
\BEPGL{1}, -b         & sales        & $L$                       & no  \\
\BEPGL{0}, -const, -b & sales        & $L$, balance equations    & at regeneration  \\
\BEPG, $\lambda \in (0,1)$ & sales   & $L$, balance equations    & at regeneration  \\
Memoryless   & sales             & none                      & no  \\
GAE \citep{schulman2015high}         & sales & none & every period \\
CO \citep{goldberg2016asymptotic}    & simulated cost    & none                   & --- \\
CBS \citep{xin2021understanding}     & simulated cost    & none                   & --- \\
DP                                   & demand & $F$, balance equations        & --- \\
\bottomrule
\end{tabular}
\end{table}

\subsection{Problem Instances and Training Specifications} \label{sec:training_specs}
An instance is a triple $(L, b, F)$ consisting of a lead time, a lost-sales penalty, and a demand distribution. We fix the holding cost at $h = 1$ and vary the lead time over $L \in \{1, 2, 5, 10, 25\}$, the penalty over $b \in \{1, 4, 9, 19\}$, and the demand distribution over four families with a common mean of $25$ units, indexed by their coefficient of variation (CV) so that differences reflect distributional shape rather than scale. The capacity is set to $U \coloneqq \lceil 25(L+1) + 5\sigma_D\sqrt{L+1}\rceil$, where $\sigma_D$ denotes the standard deviation of the per-period demand, which places $U$ five standard deviations of cumulative lead time demand above its mean, so it constrains the policy only negligibly. \Cref{tab:instances} collects the values. Rather than the full grid, we run three sweeps through a base instance, defined as $L=5$, $b=9$ and truncated normal demand with a coefficient of variation of $0.40$. Each sweep varies one parameter of the base instance and keeps the others fixed, which gives $17$ instances in total.

The policy is a squashed Gaussian on the state-dependent interval $(0, U-P_t)$. All configurations use one hidden layer of 20 units (64 units at L = 25) and Adam \citep{kingma2014adam}, with the exact construction and the hyperparameters deferred to \Cref{app:training_specs}. Each instance $(L, b, F)$ is a separate learning problem, and a run is one algorithm configuration on one instance with one seed. A policy trained on one instance is never evaluated on another.

The cost parameter ratio determines whether the bootstrapping mechanism of \BEPG binds at all. At $b/h \in \{1,4,9\}$ stockouts are frequent and the influence window is short, so \BEPGL{0} and \BEPGL{1} separate sharply. Under a $b/h$ ratio of 19 and a well-performing policy, the fill rate is high and stockouts are rare. Consequently, the expected influence window $N_t$ is long, and the two algorithms coincide by construction for most decisions, which is also the regime in which the $\lambda$ frontier is informative because the surviving weight $\lambda^{n}$ is not driven to zero, where $n$ denotes the number of stockouts per effective horizon. The low penalties separate the estimators at convergence, whereas the high penalties separate them early in training, when the initial policy still stocks out frequently.
 
\begin{table}[t]
\caption{Problem instances considered in the experimental study. All demand families share a mean of $25$ units and are indexed by their coefficient of variation. For the truncated normal, the reported CVs are those of $[D]^+$ rather than of the underlying normal distribution. The truncation is negligible for $\sigma_D\in\{5,10\}$ and raises the realized mean to $25.3$ for $\sigma_D=15$.}
\label{tab:instances}
\centering
\small
\begin{tabular}{@{}ll@{}}
\toprule
Parameter & Values \\
\midrule
Holding cost $h$                       & $1$ \\
Lost-sales cost $b$                    & $\{1,\,4,\,9,\,19\}$ \\
Lead time $L$                          & $\{1,\,2,\,5,\,10,\,25\}$ \\
Capacity $U$                           & $\bigl\lceil 25(L+1) + 5\sigma_D\sqrt{L+1} \bigr\rceil$ \\
\midrule
\multicolumn{2}{@{}l}{\textit{Demand distributions} (mean $25$ throughout)} \\
Truncated normal (N)                & $[D]^+, D\sim\mathcal{N}(25,\sigma_D^2)$, $\sigma_D\in\{5,\,10,\,15\}$ ($\mathrm{CV}=0.20,\,0.40,\,0.57$) \\
Uniform (U)                          & $\mathrm{Unif}(15,35),\mathrm{Unif}(5,45),\mathrm{Unif}(0,50)$ ($\mathrm{CV}=0.23,\,0.46,\,0.58$) \\
Gamma (G)                           & shape $k_D\in\{25,\,6.25,\,3\}$, mean $=25$ ($\mathrm{CV}=0.20,\,0.40,\,0.58$) \\
Exponential (E)                     & rate $1/25$ ($\mathrm{CV}=1$) \\
\bottomrule
\end{tabular}
\end{table}

\subsection{Evaluation Criteria} \label{sec:evaluation}

\paragraph{Cost and Sample Efficiency.}

All methods are evaluated on the undiscounted average true cost per period,
\begin{equation}\label{eq:avgcost}
    \bar C(T_{\mathrm{eval}}) \coloneqq \frac{1}{T_{\mathrm{eval}}}\sum_{t=1}^{T_{\mathrm{eval}}}
    \Bigl( h\,[I_t - D_t]^{+} + b\,[D_t - I_t]^{+} \Bigr),
\end{equation}
with the warm-up prefix discarded. 
Because the cost level varies by orders of magnitude across $L$ and $b$, we report optimality gaps relative to the DP solution where it is tractable and, otherwise, costs normalized by the better of the two tuned structured heuristics CO or CBS.
The effect the estimators are designed to have is on the quality of the learning signal and therefore on how quickly a cost level is reached. 
During training, the current policy is evaluated every 100 policy updates by the cost in \Cref{eq:avgcost}, averaged over 30 demand paths of length $T_{\mathrm{eval}} = 10^{4}$. Over the 5{,}000 updates this yields a learning curve of 51 evaluation points per seed, from which we compute three cost criteria: (i) the final cost is the value at the last evaluation point, (ii) the terminal-window cost averages over the last $20\%$ of the evaluation points, which measures where training ends with less noise than a single point, (iii) the area under the learning curve averages over all evaluation points and thus also reflects how quickly a cost level is reached.

\paragraph{Gradient Variance.}
Since the theoretical claims concern the estimators rather than the resulting policies, we measure their variance directly. We save the parameters every 1{,}000 policy updates, which gives six checkpoints per instance. At each checkpoint of a single diagnostic run, we freeze $\theta$ and draw $N$ independent rollouts. Each rollout yields one gradient estimate $\hat g$ per configuration, and we report the empirical variance
\begin{equation*}
  \widehat{\mathrm{Var}}\bigl[\hat g\bigr] = \frac{1}{N}\sum_{i=1}^{N}\bigl\lVert \hat g_i \bigr\rVert^{2} - \biggl\lVert \frac{1}{N}\sum_{i=1}^{N} \hat g_i \biggr\rVert^{2}
\end{equation*}
relative to that of Monte Carlo on the same rollouts, which \Cref{thm:variance} predicts to be at most one. 
We exclude the last few effective horizons of each rollout. Near the boundary, members that bootstrap there estimate the untruncated return, whereas REINFORCE and the shift-only configuration deliver the much smaller truncated one. Including these decisions would credit the latter with a variance reduction that merely reflects a smaller return.

\BEPG and the baselined algorithms require a value estimate. The learned critic is trained on data from earlier policies and therefore only approximates the value of the current policy, whereas \Cref{thm:variance}\,(ii) and~(iii) assume the exact one. To evaluate the influence of an inexact critic, we also use a fitted critic, obtained at each checkpoint by a least-squares regression of the realized returns on the state over a separate set of rollouts. The delay-aware baseline is estimated in the same way. The fitted critic is close to the exact value function, while the learned critic shows how the estimators behave in training. Details are given in \Cref{app:experiments}.

The diagnostics use a fixed discount factor $\gamma = 0.95$ for all lead times, whereas training, and hence every cost result in \Cref{sec:results}, uses $\gamma = 1 - 1/(10L)$. Under the training convention, the predicted variance ratio of the shift, $\gamma^{2L} \approx e^{-0.2}$, barely changes with $L$. Fixing $\gamma$ isolates the effect of the lead time, which \Cref{thm:variance}\,(i) predicts to drive the variance reduction. At $L \ge 10$, the resulting effective horizon of 20 periods is short relative to the lead time, so the pre-arrival block carries a large share of the return. The variance factors at these lead times therefore describe the estimators at a fixed discount and are not a direct measure of the variance during training.

\paragraph{Gradient Bias.}
\Cref{thm:unbiased}\,(ii) guarantees unbiasedness only under an exact critic, so we ask whether the bias introduced by a learned one is detectable. The natural comparison is against the true gradient, which is not available, so we compare against the Monte Carlo estimator, which is unbiased for the same quantity, and evaluate both on the same rollouts.
That difference is still an estimate, so we report it in units of its own standard error after correcting for the noise it carries. A value near or below one means the measured deviation is no larger than what sampling alone would produce and is therefore consistent with no bias. Values well above one indicate a deviation that sampling noise alone does not explain.

\paragraph{Structural Diagnostics.}
Whether the bootstrapping mechanism binds at all is an instance property, so we report the realized distribution of the influence window $N_t$ and the fraction of decisions whose window is closed by the rollout boundary and not by a stockout.
Rather than being a measure of performance it is what makes the ablation interpretable, because \BEPGL{0} and \BEPGL{1} coincide by construction on any decision whose influence window is not closed by a stockout. Reporting the window at several training stages also shows that the binding regime is not a fixed property of the cost ratio alone. A policy that has not yet learned to order enough runs out of stock frequently, so the bootstrapping schedule takes effect early in training, even at cost ratios where it plays a minor role at convergence.

\subsection{Results}\label{sec:results}
 
\paragraph{Cost and Sample Efficiency.}
\Cref{tab:paired} summarizes the paired comparisons. The instance $L = 5$, $b = 1$ is excluded from the pooled cost comparison because the initial policy already costs only 1.07 times the anchor, so the learning curves start close to their final level and the area under the curve and the speedup are not informative. Its per-instance results are reported in \Cref{tab:percell}.

Without a baseline, the shift alone makes \BEPGL{1} cheaper than REINFORCE on all 16 instances under all three criteria. \BEPGL{0}-const gives the largest gain in AUC of the unbaselined ladder, and Memoryless is worse than REINFORCE, which confirms the value of the augmented state. With the delay-aware baseline, \BEPGL{0}-b is cheaper than REINFORCE-b on all 16 instances under every criterion and reaches the final cost of REINFORCE-b with 2.83 times fewer interactions. Since \BEPGL{1}-b alone does not improve on REINFORCE-b, this gain comes from bootstrapping at the regeneration epoch.
 
\begin{figure}[t]
  \centering
  \begin{tikzpicture}
    \begin{groupplot}[
        group style={group size=3 by 1, horizontal sep=1.0cm},
        width=0.345\textwidth, height=0.30\textwidth,
        ymin=0, ymax=15.5,
        ylabel style={font=\small}, xlabel style={font=\small},
        tick label style={font=\footnotesize},
        ymajorgrids, grid style={gray!25},
        every axis plot/.append style={thick},
      ]
      \nextgroupplot[
        title={\small (a) Lead time $L$ ($b=9$)},
        ylabel={AUC cost reduction (\%)},
        xmode=log, log basis x=10,
        xtick={1,2,5,10,25}, xticklabels={1,2,5,10,25},
        xmin=0.8, xmax=32,
        legend to name=sweepslegend, legend columns=2,
        legend style={font=\footnotesize, draw=none, column sep=8pt},
      ]
      \addplot[color=color_blue, mark=*] coordinates {(1,1.88) (2,1.93) (5,4.30) (10,8.97) (25,13.81)};
      \addlegendentry{\BEPGL{0}-b vs.\ REINFORCE-b}
      \addplot[color=color_blue_light, mark=o, dashed] coordinates {(1,1.20) (2,1.74) (5,4.81) (10,9.32) (25,13.90)};
      \addlegendentry{\BEPGL{0}-b vs.\ \BEPGL{1}-b}
      \nextgroupplot[
        title={\small (b) Penalty $b$ ($L=5$)},
        xtick={1,4,9,19}, xmin=0, xmax=20,
      ]
      \addplot[color=color_blue, mark=*] coordinates {(1,2.43) (4,3.27) (9,4.30) (19,5.56)};
      \addplot[color=color_blue_light, mark=o, dashed] coordinates {(1,2.69) (4,3.60) (9,4.81) (19,6.41)};
      \nextgroupplot[
        title={\small (c) Demand CV ($L=5$, $b=9$)},
        xmin=0.1, xmax=1.08, xtick={0.2,0.4,0.6,0.8,1.0},
        legend style={font=\scriptsize, draw=none, fill=none, at={(0.98,0.98)}, anchor=north east},
      ]
      \addplot[color=color_blue, mark=*] coordinates {(0.20,9.19) (0.40,4.30) (0.568,2.77)};
      \addlegendentry{N}
      \addplot[color=color_blue, mark=square*, densely dotted] coordinates {(0.23,9.29) (0.46,3.27) (0.58,2.74)};
      \addlegendentry{U}
      \addplot[color=color_blue, mark=triangle*, dashdotted] coordinates {(0.20,10.54) (0.40,4.07) (0.58,2.36)};
      \addlegendentry{G}
      \addplot[color=color_blue, mark=diamond*, only marks, mark size=3pt] coordinates {(1.0,1.37)};
      \addlegendentry{E}
    \end{groupplot}
  \end{tikzpicture}
  \\[2pt]
  \pgfplotslegendfromname{sweepslegend}
  \caption{Paired reduction in the area under the learning curve achieved by \BEPGL{0}-b along the three sweeps through the base instance ($L=5$, $b=9$, truncated normal with CV $0.40$). Panel (c) compares against REINFORCE-b for each demand family.}
  \label{fig:sweeps}
\end{figure}
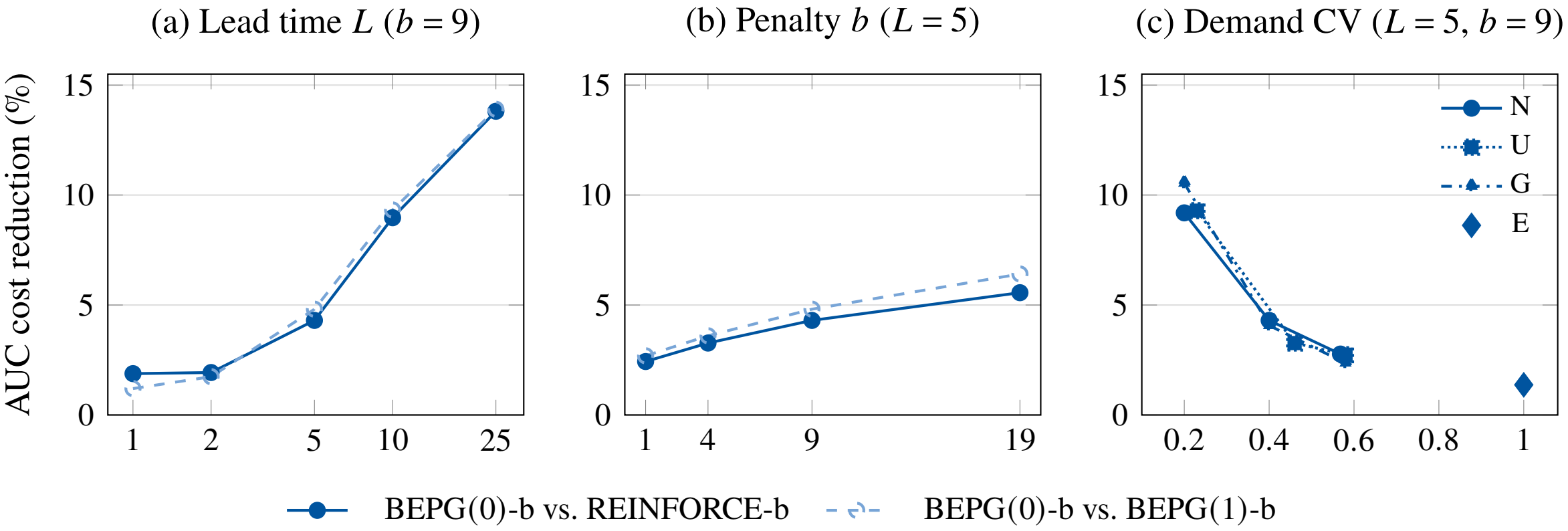

\Cref{fig:sweeps} shows that the advantage of \BEPGL{0}-b grows with the lead time, from $1.9\%$ at $L=1$ to $13.8\%$ at $L=25$, with the speedup rising from $1.79$ to $4.86$. This is the regime the method is designed for, since the pre-arrival block and the effective horizon both grow with $L$. The advantage also grows with the penalty and is largest for low demand variability, which the structural diagnostics below explain. Per-instance results are reported in \Cref{tab:cost,tab:percell} in \Cref{app:results}.
 
Against GAE, \BEPGL{0}-b reaches the same cost level. Its final cost is lower than that of GAE(1) on 15 of 16 instances, and against GAE(0.95), the best constant trace, the two are within $0.2\%$ on average. Compared with the best GAE trace chosen per instance in hindsight, \BEPGL{0}-b is cheaper or tied on 8 of 17 instances and never more than $0.3\%$ more expensive, without any trace parameter to tune. At $L=25$ the constant trace becomes fragile, and \BEPGL{0}-b is cheaper than GAE(0.95) on 18 of 20 seeds. \BEPGL{0}-b comes within $5.1\%$ of the DP optimum at $L \le 2$. At $L = 25$, it is 1.9\% cheaper than tuned CBS and within 3.8\% of the tuned constant-order policy, which is asymptotically optimal as $L \to \infty$.

\begin{table}[t]
  \centering
  \small
  \caption{Paired cost reduction $\Delta \coloneqq (\bar{C}_{\mathrm{ref}} - \bar{C})/\bar{C}_{\mathrm{ref}}$ of the method relative to the reference, pooled over the 16 instances used for the cost comparison. Positive values favor the method, and Wins counts the instances on which the method is cheaper. AUC is the area under the learning curve. The speedup is the median ratio of environment interactions needed to reach the final cost of the reference.}
  \label{tab:paired}
  \setlength{\tabcolsep}{4pt}
  \begin{tabular}{@{}llrrrrrrr@{}}
    \toprule
    & & \multicolumn{2}{c}{AUC} & \multicolumn{2}{c}{Terminal window} & \multicolumn{2}{c}{Final} & \\
    \cmidrule(lr){3-4}\cmidrule(lr){5-6}\cmidrule(lr){7-8}
    Method & Reference & $\Delta$ & Wins & $\Delta$ & Wins & $\Delta$  & Wins & Speedup \\
    \multicolumn{9}{@{}l}{\emph{Without baseline}} \\
    \BEPGL{1} & REINFORCE & $+2.08\%$ & 16 & $+1.29\%$ &  16  & $+0.91\%$ & 16 & $1.10$ \\
    \BEPGL{0} & REINFORCE & $+1.92\%$ & 16 & $+1.35\%$ & 12  & $+1.09\%$ & 9 & $1.09$  \\
    \BEPGL{0}-const & REINFORCE & $+7.48\%$ & 16 & $+2.07\%$ & 10 & $+0.11\%$ & 8 & $1.48$ \\
    Memoryless & REINFORCE & $-5.29\%$ & 1 & $-3.96\%$ & 0  & $-3.20\%$ & 0 & $0.77$ \\
    \midrule
    \multicolumn{9}{@{}l}{\emph{With baseline}} \\
    \BEPGL{1}-b & REINFORCE-b & $-0.51\%$  & 2 & $-0.15\%$ & 2 & $-0.37\%$ & 4 & $1.00$  \\
    \BEPGL{0}-b & REINFORCE-b & $+5.33\%$  & 16 & $+2.61\%$ & 16 & $+2.60\%$ & 16 & $2.83$ \\
    \BEPGL{0}-b & \BEPGL{1}-b & $+5.78\%$ & 16 & $+2.75\%$ & 16 & $+2.91\%$ & 16 & $3.00$ \\
    \midrule
    \multicolumn{9}{@{}l}{\emph{Against GAE}} \\
    \BEPGL{0}-b & GAE(1) & $-1.27\%$ & 6 & $+0.18\%$  & 15 & $+0.22\%$ & 15 & $1.03$  \\
    \BEPGL{0}-b & GAE(0.99) & $-1.37\%$ & 6 & $+0.07\%$  & 11 & $+0.11\%$ & 14 & $1.00$   \\
    \BEPGL{0}-b & GAE(0.95) & $-0.73\%$ & 2 & $+0.20\%$ & 7 & $+0.18\%$ & 5 & $0.96$  \\
    \bottomrule
  \end{tabular}
\end{table}
 
\begin{figure}[t]
  \centering
  \begin{tikzpicture}
    \begin{groupplot}[
        group style={group size=2 by 1, horizontal sep=1.6cm},
        width=0.47\textwidth, height=0.38\textwidth,
        ylabel style={font=\small}, xlabel style={font=\small},
        tick label style={font=\footnotesize},
        grid style={gray!25},
      ]
      \nextgroupplot[
        title={\small (a) Shift, measured against $\gamma^{2L}$},
        xmode=log, ymode=log, xmin=0.06, xmax=1.1, ymin=0.06, ymax=1.1,
        xlabel={Predicted $\gamma^{2L}$}, ylabel={Measured variance ratio},
        xtick={0.1,0.2,0.5,1}, xticklabels={0.1,0.2,0.5,1},
        ytick={0.1,0.2,0.5,1}, yticklabels={0.1,0.2,0.5,1},
        grid=major,
        legend style={font=\footnotesize, at={(0.03,0.97)}, anchor=north west, draw=none, fill=white, fill opacity=0.8, text opacity=1},
      ]
      \addplot[gray, dashed, domain=0.06:1.1, samples=2, forget plot] {x};
      \addplot[only marks, mark=*, color=color_blue, mark size=2.2pt] coordinates {(0.9025,0.9021) (0.8145,0.8142) (0.5987,0.5985) (0.3585,0.3585) (0.07694,0.07691)};
      \addlegendentry{$\gamma = 0.95$ fixed}
      \addplot[only marks, mark=square*, color=color_blue_light, mark size=2pt] coordinates {(0.81,0.8093) (0.8145,0.8142) (0.8171,0.8163) (0.8179,0.8170) (0.8184,0.8174)};
      \addlegendentry{$\gamma = 1-1/(10L)$}
      \node[font=\scriptsize, anchor=south west] at (axis cs:0.08,0.067) {$L=25$};
      \node[font=\scriptsize, anchor=west] at (axis cs:0.37,0.3585) {$L=10$};
      \node[font=\scriptsize, anchor=west] at (axis cs:0.62,0.5987) {$L=5$};
      \node[font=\scriptsize, anchor=south east] at (axis cs:0.88,0.83) {$L=1$};
      \node[font=\scriptsize] at (axis cs:0.55,0.8) {$L=2$};

      \nextgroupplot[
        title={\small (b) Variance relative to REINFORCE-b},
        xmode=log, ymode=log,
        xtick={1,2,5,10,25}, xticklabels={1,2,5,10,25}, xmin=0.8, xmax=32,
        ymin=1e-5, ymax=2,
        xlabel={Lead time $L$}, ylabel={Relative variance},
        ymajorgrids,
        legend style={font=\footnotesize, at={(0.03,0.03)}, anchor=south west, draw=none, fill=white, fill opacity=0.8, text opacity=1},
        every axis plot/.append style={thick},
      ]
      \addplot[color=color_gray, mark=none, densely dotted] coordinates {(0.8,1) (32,1)};
      \addlegendentry{REINFORCE-b}
      \addplot[color=color_orange, mark=triangle*, very thick] coordinates {(1,0.3103) (2,0.2511) (5,0.05864) (10,0.005494) (25,0.009872)};
      \addlegendentry{GAE(1)}
      \addplot[color=color_blue_light, mark=o, very thick] coordinates {(1,0.2534) (2,0.2107) (5,0.05577) (10,0.01391) (25,0.01694)};
      \addlegendentry{\BEPGL{1}-b}
      \addplot[color=color_blue, mark=*, very thick] coordinates {(1,0.2131) (2,0.1695) (5,0.01774) (10,0.0002651) (25,0.0008999)};
      \addlegendentry{\BEPGL{0}-b}
    \end{groupplot}
  \end{tikzpicture}  
  \caption{Gradient variance of the frozen policy at the last checkpoint on the lead time sweep ($L \in \{1,2,5,10,25\}$, $b = 9$, truncated normal demand with CV $0.40$). (a) Variance ratio of the shifted estimator to Monte Carlo against the prediction $\gamma^{2L}$ (dashed). At $L=2$ both discount conventions coincide, since $1-1/(10L) = 0.95$. (b) Variance of the baselined estimators relative to REINFORCE-b along the lead time sweep.}
  \label{fig:variance}
\end{figure}
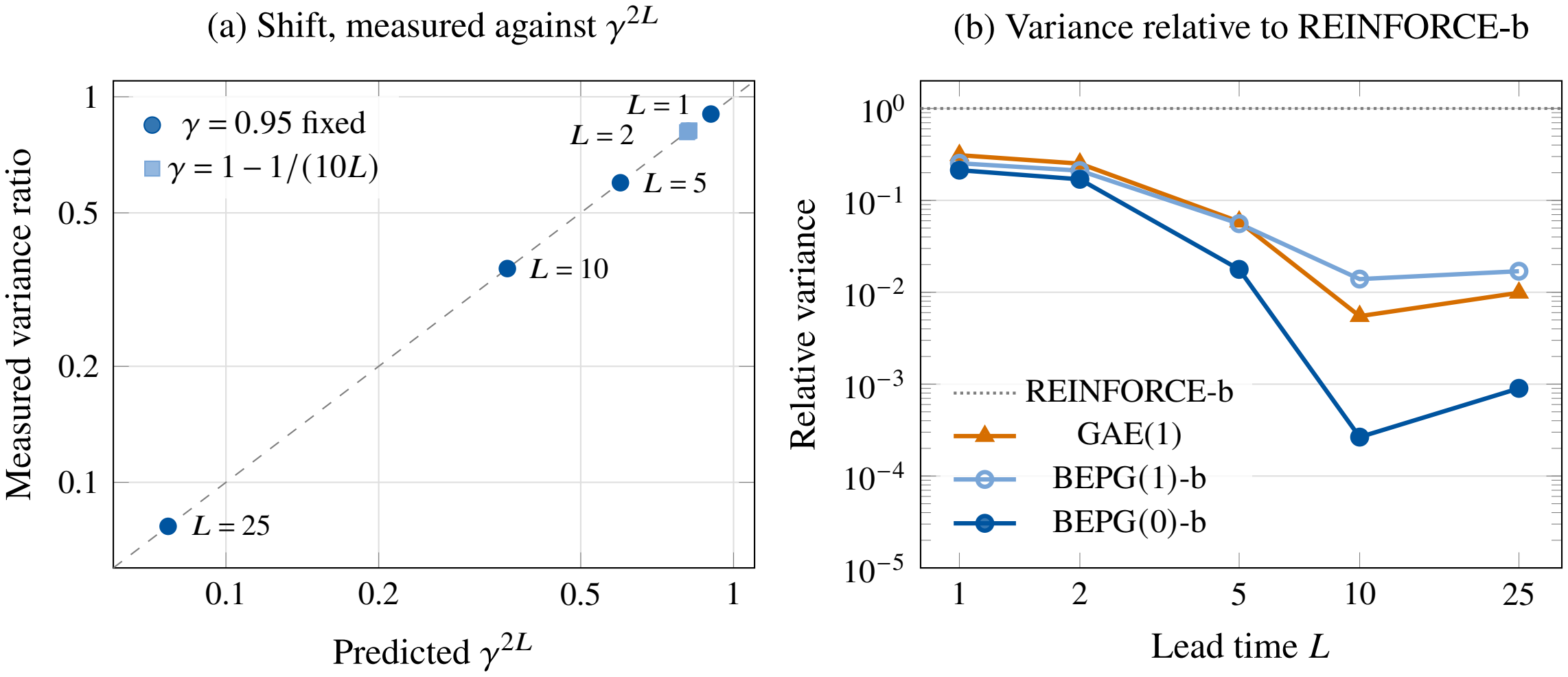

\paragraph{Gradient Variance.}
Since $\Gshift_t \approx \gamma^{L} G_t$, \Cref{thm:variance}\,(i) predicts a variance ratio of about $\gamma^{2L}$ for the shift. \Cref{fig:variance}\,(a) confirms this to within $0.12\%$ at every lead time and under both discount conventions. With $\gamma = 0.95$ fixed, the shift alone removes $92\%$ of the variance at $L=25$. Combined with the delay-aware baseline, the structural components become far more effective (\Cref{fig:variance}\,(b)). \BEPGL{0}-b reduces the variance of REINFORCE-b by a factor of $56$ at $L=5$ and of more than $1000$ at $L \ge 10$. It has a lower variance than \BEPGL{1}-b on all 18 instances, by a median factor of about $3.3$, which confirms \Cref{thm:variance}\,(ii). Without a baseline, bootstrapping adds little beyond the shift, because the variance is then dominated by the squared level. The cross terms of \Cref{rem:termwise} account for a median of $0.3\%$ of the variance.
 
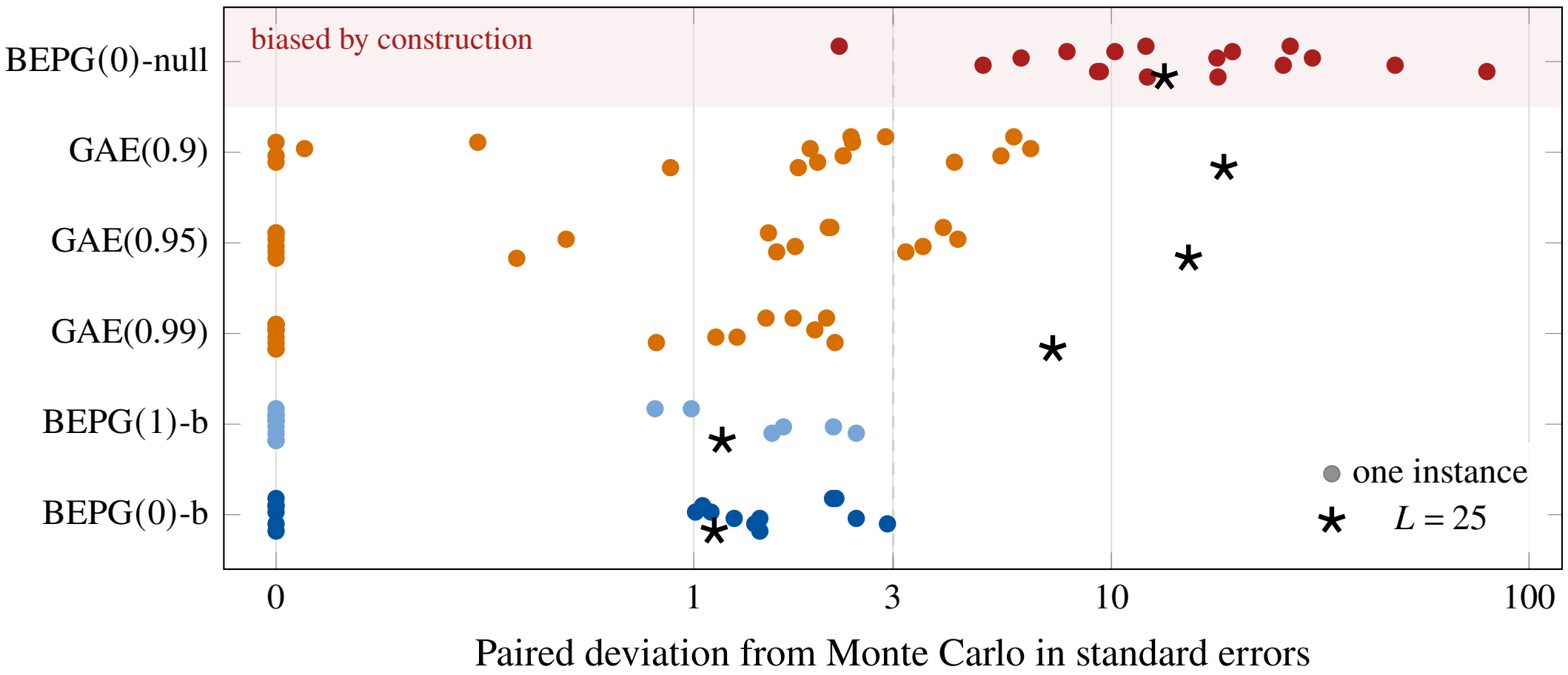
\begin{figure}[t]
  \centering
  \begin{tikzpicture}
    \begin{axis}[
        width=0.82\textwidth, height=0.40\textwidth, axis on top,
        xmode=log, xmin=0.075, xmax=120,
        xtick={0.1,1,3,10,100}, xticklabels={$0$,$1$,$3$,$10$,$100$},
        ymin=0.4, ymax=6.6,
        ytick={1,2,3,4,5,6},
        yticklabels={\BEPGL{0}-b, \BEPGL{1}-b, GAE(0.99), GAE(0.95), GAE(0.9), \BEPGL{0}-null},
        xlabel={Paired deviation from Monte Carlo in standard errors},
        xlabel style={font=\small}, tick label style={font=\footnotesize},
        xmajorgrids, grid style={gray!25},
        legend style={font=\footnotesize, at={(0.99,0.03)}, anchor=south east, draw=none, fill=white, fill opacity=0.85, text opacity=1},
      ]
      \fill[color_red!6] (axis cs:0.075,5.5) rectangle (axis cs:120,6.6);
      \node[font=\scriptsize, color=color_red, anchor=north west] at (axis cs:0.08,6.55) {biased by construction};
      \draw[black, dashed] (axis cs:3,0.4) -- (axis cs:3,6.6);
      \addlegendimage{only marks, mark=*, color=color_gray, mark size=2pt}
      \addlegendentry{one instance}
      \addlegendimage{only marks, mark=star, color=black, mark size=3.5pt, very thick}
      \addlegendentry{$L=25$}
      \addplot[only marks, mark=*, color=color_blue, mark size=2pt, forget plot] coordinates {(2.91,0.90) (2.45,0.96) (1.01,1.03) (1.05,1.10) (0.1,1.18) (1.44,0.82) (1.4,0.90) (1.44,0.96) (1.1,1.03) (0.1,1.10) (2.15,1.18) (0.1,0.82) (0.1,0.90) (1.25,0.96) (0.1,1.03) (0.1,1.10) (2.19,1.18)};
      \addplot[only marks, mark=*, color=color_blue_light, mark size=2pt, forget plot] coordinates {(2.45,1.90) (2.16,1.97) (0.1,2.04) (0.1,2.10) (0.808,2.17) (0.1,1.82) (1.54,1.90) (1.64,1.97) (0.1,2.04) (0.1,2.10) (0.1,2.17) (0.1,1.82) (0.1,1.90) (0.1,1.97) (0.1,2.04) (0.1,2.10) (0.987,2.17)};
      \addplot[only marks, mark=*, color=color_orange, mark size=2pt, forget plot] coordinates {(0.1,2.90) (0.1,2.96) (0.1,3.04) (0.1,3.10) (1.73,3.17) (0.1,2.83) (2.18,2.90) (1.13,2.96) (1.95,3.04) (0.1,3.10) (2.08,3.17) (0.1,2.83) (0.814,2.90) (1.27,2.96) (0.1,3.04) (0.1,3.10) (1.49,3.17)};
      \addplot[only marks, mark=*, color=color_orange, mark size=2pt, forget plot] coordinates {(0.1,3.90) (0.1,3.96) (0.1,4.04) (1.51,4.11) (2.1,4.17) (0.377,3.83) (3.22,3.90) (1.75,3.96) (4.29,4.04) (0.1,4.11) (3.96,4.17) (0.1,3.83) (1.58,3.90) (3.54,3.96) (0.495,4.04) (0.1,4.11) (2.13,4.17)};
      \addplot[only marks, mark=*, color=color_orange, mark size=2pt, forget plot] coordinates {(0.1,4.89) (0.1,4.96) (0.117,5.04) (2.4,5.11) (2.38,5.17) (1.78,4.83) (4.21,4.89) (2.28,4.96) (6.41,5.04) (0.1,5.11) (5.84,5.17) (0.88,4.83) (1.98,4.89) (5.44,4.96) (1.9,5.04) (0.304,5.11) (2.88,5.17)};
      \addplot[only marks, mark=*, color=color_red, mark size=2pt, forget plot] coordinates {(79.3,5.89) (47.8,5.96) (6.08,6.04) (19.5,6.11) (2.23,6.17) (18,5.83) (9.41,5.89) (4.93,5.96) (30.3,6.04) (10.2,6.11) (26.8,6.17) (12.2,5.83) (9.27,5.89) (25.8,5.96) (17.9,6.04) (7.83,6.11) (12.1,6.17)};
      \addplot[only marks, mark=star, color=black, mark size=3.5pt, very thick, forget plot] coordinates {(1.12,0.82) (1.17,1.82) (7.24,2.83) (15.3,3.83) (18.6,4.83) (13.4,5.83)};
    \end{axis}
  \end{tikzpicture}
  \caption{Paired deviation from the Monte Carlo direction in standard errors at the last checkpoint of each of the 18 instances, including the warm-started variant of $L=5$, $b=19$. Points right of the dashed line indicate detectable bias. Deviations below their own standard error are drawn at zero. The top row is an estimator that is biased by construction and shows that the test can detect bias.}
  \label{fig:bias}
\end{figure}

\paragraph{Gradient Bias.}
To check that the bias test is sensitive enough, we include the estimator \BEPGL{0}-null, which is biased by construction as it  discards the continuation value after the first stockout (\Cref{thm:unbiased}\,(iii)). \Cref{fig:bias} shows that the test clearly flags it. In contrast, \BEPGL{0}-b and \BEPGL{1}-b never exceed three standard errors. GAE(0.95) and GAE(0.9) are each detectably biased on 5 of 18 instances, and at $L=25$ GAE(0.95) deviates by $15.3$ standard errors against $1.1$ for \BEPGL{0}-b. A constant trace exposes the gradient to critic error at every period, whereas \BEPGL{0}-b bootstraps only at the epochs certified by the balance equations.

\paragraph{Structural Diagnostics.}
The bootstrapping mechanism of \BEPGL{0} acts only on decisions whose influence window $N_t$ is closed by a stockout before the end of the rollout. For all other decisions, \BEPGL{0} and \BEPGL{1} coincide. How often the bootstrap binds is therefore a property of the operating point, and \Cref{tab:structural} in \Cref{app:results} reports it at the first and the last checkpoint of every instance. We see that the initial untrained policy stocks out frequently on almost every instance, for example in $71\%$ of periods at the base instance, so the median influence window is a single period and nearly every decision is bootstrapped. How much this changes during training depends on the cost ratio. At $b=1$ the stockout frequency stays at $73\%$ and the window remains short throughout. At $b=19$ the frequency falls to $1.2\%$, the mean window grows from $1.7$ to $215$ periods, and $81\%$ of the windows end at the rollout boundary rather than at a stockout.
 
This explains the pattern in \Cref{fig:sweeps}. The bootstrap pays off mainly while the policy is still poor and stocks out often, and this phase is what the area under the learning curve measures. Accordingly, the gain is largest on the instances whose initial policy is furthest from the anchor. 
The penalty $b=19$ and the three low-variability demand distributions start at $3.6$ to $5.3$ times the anchor and show the largest gains, whereas the exponential distribution starts at $1.06$ times the anchor and shows the smallest. In the terminal window, where the bootstrap binds less often, the gain is smaller and hardly depends on the penalty, ranging from $1.7\%$ to $2.8\%$ over $b \in \{1,4,9,19\}$.
 
\paragraph{The $\lambda$ Frontier.}
The parameter $\lambda$ controls how strongly \BEPG bootstraps at a stockout. Because $\lambda$ acts once per stockout, a decision that faces $n$ stockouts within an effective horizon retains a weight of $\lambda^{n}$ on the realized rewards. Early in training, stockouts may be so frequent that $\lambda^{n}$ is close to zero for every $\lambda<1$, and all interior values behave like $\lambda=0$. We therefore trace the frontier on a variant of the instance $L=5$, $b=19$ that is warm-started from tuned CBS. At its last checkpoint the policy stocks out in $1.6\%$ of periods, which amounts to $n=0.82$ stockouts per effective horizon, so the retained weight covers the whole range from $0$ to $1$ over the $\lambda$ grid (\Cref{tab:frontier} in \Cref{app:results}).
 
\Cref{thm:variance}\,(iii) predicts that the earliest certified epoch is the best place to bootstrap ($\lambda=0$). \Cref{fig:frontier} confirms this. With the delay-aware baseline, the variance relative to REINFORCE-b rises from $0.087$ at $\lambda=0$ to $0.103$ at $\lambda=1$ with the fitted critic and from $0.110$ to $0.122$ with the learned critic, and every point lies below GAE(1). The spread is moderate because the median window of $94$ periods is almost twice the effective horizon of $50$ periods, so the tail that the bootstrap replaces is already heavily discounted. The final cost is the same across the grid, at $1.028$ to $1.029$ times the anchor, and no point is detectably biased. Choosing $\lambda=0$ therefore costs nothing, and \BEPG has no trace parameter that needs tuning. Without a baseline the sweep is flat within $0.4\%$, again because the squared return level dominates the variance.
 

%% file: sections/6_conclusions.tex
\section{Conclusions} \label{sec:conclusions}

We have shown that the delay structure of a lost-sales inventory system can be read off the balance equations and used directly for credit assignment in policy gradient methods. Our results show that credit assignment does not have to rely on generic heuristics when the dynamics of the system are partly known. Standard methods treat the question of which rewards to credit to an action as a statistical problem, either through temporal discounting or through a trace parameter that balances bias against variance. In inventory control, much of this question has an exact answer. The lead time tells us when the influence of an order begins, and the inventory trajectory tells us when it stops. Using this information turns a tuning problem into a modeling step. It also explains why constant traces can become biased while \BEPGL{0} shows no detectable bias. A constant trace relies on the critic in every period, whereas \BEPG relies on it only at epochs where the order has provably stopped affecting the inventory level. More generally, \BEPG occupies a middle ground between model-free reinforcement learning and differentiable simulators. It uses the structure of the system, but only to decide which rewards to use, and therefore works with the sales data a retailer actually records rather than with uncensored demand.

From a practical standpoint, the method is a simple adaptation to an existing training framework. The lead time is usually observed and stockouts are recorded. The method adds no hyperparameter that requires tuning, and the improvement is largest where reinforcement learning is otherwise most difficult to use, namely at long lead times and early in training. Long lead times are typical for global sourcing, and fast early learning matters whenever policies must be retrained frequently, for example after changes in demand, suppliers, or cost parameters. 

Similar principles carry over to other systems in which actions affect outcomes only after a known delay and their influence ends at an observable event, for example perishable inventory, where a batch stops affecting the system once it is sold or expires, or maintenance planning, where the effect of an intervention ends at the next failure or replacement. Identifying such effects in other control problems, including inventory models with stochastic lead times or multiple echelons, presents a compelling opportunity for future research.

%% file: sections/7_appendix.tex
\section{Auxiliary Results and Conventions}\label{app:aux}
 
\paragraph{Term-Wise versus Estimator-Wise Variance.}
As noted in \Cref{rem:termwise}, the guarantees of \Cref{thm:variance} hold summand by summand. The variance of the estimator itself contains another term. Writing $\hat g=\sum_t\gamma^{t-1}\psi_t G_t$, it holds
\begin{equation*}
    \Var{\hat g}=\sum_t\gamma^{2(t-1)}\Var{\psi_t  G_t}
    + 2\sum_{t<t'}\gamma^{t+t'-2}
    \operatorname{tr}\Cov\bigl(\psi_tG_t,\psi_{t'}G_{t'}\bigr).
\end{equation*}
\Cref{thm:variance} controls the first sum. It says nothing about the second, whose sign is not determined, so a term-wise guarantee does not by itself imply a smaller estimator variance. We therefore report the variance of the full estimator next to the term-wise quantity in \Cref{sec:results}, which shows directly how much the cross terms contribute.
 
\paragraph{Discount Conventions.}
The factor $\gamma^{L}$ is retained inside $\Gshift_t$ and $\Gboot_t$ so that no rescaling is needed for unbiasedness. Alternatively, the discount could be re-indexed as $\sum_{k\ge L}\gamma^{k-L}R_{t+k}=G_{t+L}$. This instead scales the estimator by the constant $\gamma^{-L}$, which is uniform across periods and therefore absorbed into the learning rate.

The outer prefactor $\gamma^{t-1}$ is exact for the objective \eqref{eq:objective} but is dropped in the experiments. Since it multiplies each summand by a deterministic constant, dropping it affects neither \Cref{thm:unbiased} term by term nor the term-wise comparisons of \Cref{thm:variance}, only the aggregation across $t$, so the common estimand of the family in the experiments is the uniformly weighted sum rather than $\nabla_\theta J(\theta)$ itself. The rollout boundary is treated as a bootstrapping epoch, which is why the residuals in \Cref{thm:unbiased} come only from the truncation of the outer sum and not from the returns themselves.

\medskip
The following lemmas provide auxiliary results needed for the proofs of \Cref{thm:unbiased,thm:variance} in the next section.

\begin{lemma}[Conditional pull-out] \label{lem:pullout}
Let $\mathcal{F}$ be a sub-$\sigma$-algebra, let $X$ be a real-valued random variable and let $Z$ be an $\mathcal{F}$-measurable random vector with $\E[\|Z\|\,|X|]<\infty$. Then
\[
    \E[ZX]=\E\bigl[Z\,\E[X\mid\mathcal{F}]\bigr].
\]
\end{lemma}
\begin{proof}
    Argue componentwise, so assume $Z$ is scalar. Since $\mathbb{E}[\abs*{ZX}] \leq \mathbb{E}[\norm{Z}\abs*{X}] < \infty$, the product $ZX$ is integrable. Since $Z$ is $\mathcal{F}$-measurable, the pull-out property gives $\E[ZX\mid\mathcal{F}] = Z\,\E[X\mid\mathcal{F}]$ almost surely. Taking expectations and applying the tower property yields the claim.
\end{proof}

The next lemma says that replacing a realized continuation return by the value function commits a zero-mean error, and that this error is bounded.
 
\begin{lemma}[One-step value errors are bounded martingale differences]
\label{lem:mds}
    For $u \ge 1$ define $\eta_{u+1} \coloneqq V^{\pi_{\theta}}(S_{u+1})-G_{u+1}$, where $G_{u+1}$ is the untruncated return of \Cref{eq:mc_return}. Then
    \begin{equation}\label{eq:mds}
        \E[\eta_{u+1}\mid\mathcal{G}_u]=0 \qquad\text{and}\qquad \abs*{\eta_{u+1}} \leq (1-\gamma)^{-1}.
    \end{equation}
\end{lemma}
 
\begin{proof}
    The state $S_{u+1}$ is $\mathcal{G}_u$-measurable by \Cref{eq:state_transition}. Since the policy is Markov and the demands are i.i.d.\ and independent of $\mathcal{G}_u$, the conditional distribution of $(R_{u+1},R_{u+2},\dots)$ given $\mathcal{G}_u$ depends on $\mathcal{G}_u$ only through $S_{u+1}$. Hence $\E[G_{u+1}\mid \mathcal{G}_u]=\E[G_{u+1}\mid S_{u+1}]=V^{\pi_{\theta}}(S_{u+1})$, which is the first claim. For the bound, $R_u\in[0,1]$ forces both $G_{u+1}$ and $V^{\pi_{\theta}}(S_{u+1})=\E[G_{u+1}\mid S_{u+1}]$ into $[0,(1-\gamma)^{-1}]$.
\end{proof}

\begin{lemma}[Horizon truncation]
\label{lem:trunc}
    With $\Psi$ as in \Cref{sec:policy_gradient}, it holds that
    \begin{itemize}
      \item[(i)] $\bigl\lVert\nabla_\theta J(\theta) - \sum_{t=1}^{T-L}\gamma^{t-1} \E[\psi_t Q^{\pi_\theta}(S_t,A_t)]\bigr\rVert \le \Psi\,\gamma^{T-L}(1-\gamma)^{-2}$
      \item[(ii)] $\bigl\lVert\E[\hat{g}^{\mathrm{MC}}] - \nabla_\theta J(\theta)\bigr\rVert \le \Psi\,\gamma^{T}(1-\gamma)^{-2} + \Psi\,T\gamma^{T}(1-\gamma)^{-1}$
      \item[(iii)] $\bigl\lVert \nabla_\theta J(\theta) \bigr\rVert \le \Psi\,(1-\gamma)^{-2}$.
    \end{itemize}
    Consequently, the residual in \Cref{thm:unbiased} is $\mathcal{O}(\gamma^{T-L}(1-\gamma)^{-2})$, and REINFORCE incurs the additional inner-truncation term $\mathcal{O}(T\gamma^{T}(1-\gamma)^{-1})$, which the bootstrapped estimators of \Cref{def:bootstrap} avoid because the boundary is treated as a bootstrapping epoch.
\end{lemma}
 
\begin{proof}
    \noindent\textbf{Part (i).}\quad By \Cref{eq:policy_gradient_theorem} the omitted terms are $\sum_{t > T-L}\gamma^{t-1}\E[\psi_t Q^{\pi_\theta}]$. Since $0 \le Q^{\pi_\theta} \le (1-\gamma)^{-1}$, each term is bounded in norm by $\gamma^{t-1}(1-\gamma)^{-1}\E\left[\lVert\psi_t\rVert\right]$, and
    $\sum_{t>T-L}\gamma^{t-1} = \gamma^{T-L}(1-\gamma)^{-1}$.
     
    \noindent\textbf{Part (ii).}\quad Decompose $\E[\hat{g}^{\mathrm{MC}}] - \nabla_\theta J(\theta) = -\sum_{t>T}\gamma^{t-1}\E[\psi_t Q^{\pi_\theta}] + \sum_{t=1}^{T}\gamma^{t-1}\E[\psi_t(G^{(T)}_t - G_t)]$, where the first sum is bounded as in (i) with $T-L$ replaced by $T$. For the second, $G_t - G^{(T)}_t = \sum_{k > T-t}\gamma^k R_{t+k} \in [0, \gamma^{T-t+1}(1-\gamma)^{-1}]$ because $R_u \in [0,1]$, so the $t$'th term is bounded in norm by $\gamma^{t-1}\gamma^{T-t+1}(1-\gamma)^{-1}\E\left[\lVert\psi_t\rVert\right] = \gamma^{T}(1-\gamma)^{-1} \E\left[\lVert\psi_t\rVert\right]$, uniformly in $t$. Summing over $t \le T$ gives the factor $T$.

    \noindent\textbf{Part (iii).}\quad By \Cref{eq:policy_gradient_theorem}, it holds that
    \[
      \bigl\lVert \nabla_\theta J(\theta) \bigr\rVert
      \leq \sum_{t\ge1} \gamma^{t-1}
        \E\bigl[\lVert \psi_t\rVert \abs*{Q^{\pi_\theta}(S_t,A_t)}\bigr]
      \leq \left(1-\gamma\right)^{-1} \sum_{t\ge1} \gamma^{t-1}
        \E\left[\lVert\psi_t\rVert\right]
      \leq \Psi(1-\gamma)^{-2},
    \]
    where the second inequality uses $0 \le Q^{\pi_\theta} \le (1-\gamma)^{-1}$, which holds because $R_u \in [0,1]$, and the third uses $\E\left[\lVert\psi_t\rVert\right] \le \Psi$ for every $t$ together with $\sum_{t\ge1}\gamma^{t-1} = (1-\gamma)^{-1}$.
\end{proof}

\section{Proofs of Results in \Cref{sec:algorithm}}\label{app:proofs}

In this section, we prove the theoretical results in \Cref{sec:algorithm}. \Cref{app:structural_facts_proofs} establishes the delay and regeneration properties of the inventory dynamics. \Cref{app:thm_unbiased_proof} and \Cref{app:thm_variance_proof} prove \Cref{thm:unbiased,thm:variance}.

\subsection{Proofs of the Structural Facts} \label{app:structural_facts_proofs}

\ShiftLemma*
\begin{proof}
    We prove this by induction on $k$. For $k=0$, $I_t$ is a component of the state $S_t$ by \Cref{eq:state}. Let $1\le k\le L-1$ and suppose the claim holds for $k-1$. With \Cref{eq:state_transition}, we have that
    \begin{equation*}
        I_{t+k}=[I_{t+k-1}-D_{t+k-1}]^{+}+A_{t+k-L},
    \end{equation*}
    and since $1\le k\le L-1$, action $A_{t+k-L}$ is a component of $S_t$ by \Cref{eq:state}. The induction hypothesis gives $I_{t+k-1}=\phi_{k-1}(S_t,D_t,\dots,D_{t+k-2})$, and it follows $I_{t+k} = \phi_k(S_t, D_t, \dots, D_{t+k-1})$ with $\phi_k(s, d_0, \dots, d_{k-1}) \coloneqq [\phi_{k-1}(s, d_0,\dots,d_{k-2}) - d_{k-1}]^+ + a_{k+1}(s)$, where $a_i(s)$ denotes the $i$'th coordinate of $s$, so that $a_{k+1}(s)$ is the component holding $A_{t+k-L}$ in the ordering of \Cref{eq:state}. The map $\phi_k$ is measurable as a composition of measurable maps and does not depend on $A_t$.
    
    For the conditional independence, note that by \Cref{eq:pseudo_cost_function,eq:reward_function}, the reward $R_{t+k}$ is a measurable function of the pair $(I_{t+k},D_{t+k})$, and hence of $(S_t,D_t,\dots,D_{t+k})$ by the first part. The demands are independent across periods and independent of the policy randomization and of $\mathcal{G}_{t-1}$. Action $A_t$ is a function of $S_t$ and the policy at time $t$ alone. Consequently,  $(D_t,\dots,D_{t+k})$ is independent of $A_t$ given $S_t$. A measurable function of $S_t$ and of a random vector that is conditionally independent of $A_t$ given $S_t$ is itself conditionally independent of $A_t$ given $S_t$, which gives \Cref{eq:onset}. Finally, taking $k=L$ in the display above gives $I_{t+L}=[I_{t+L-1}-D_{t+L-1}]^{+}+A_t=E_{t+L-1}+A_t$,  and hence $\pd I_{t+L}/\partial A_t = 1$.
\end{proof}

\InfluenceLemma*
\begin{proof}
    By \Cref{eq:state_transition}, $I_{u+1} = E_u + A_{u+1-L}$, and $E_u = 0$ gives $I_{u+1} = A_{u+1-L}$. The pipeline components of $S_{u+1}$ are $A_{u+2-L}, \dots, A_u$ by \Cref{eq:state}. Hence $S_{u+1} = (A_{u+1-L}, A_{u+2-L}, \dots, A_u)$, a deterministic function of the $L$ orders placed in periods $u+1-L, \dots, u$. Since $u \ge t+L$ we have $u+1-L \ge t+1$, so the index of every order appearing above exceeds $t$. The measurability statement $\sigma(S_{u+1}) \subseteq \sigma(A_{u+1-L},\dots,A_u)$ is immediate from this representation. 
    For the pathwise derivative, recall from \Cref{sec:inventory_model} that $\pd/\partial A_t$ holds all later orders and all demand realizations fixed, and that it is applied componentwise to vectors. The displayed representation exhibits each of the $L$ components of $S_{u+1}$ as one of the orders $A_{u+1-L},\dots,A_u$, every one of which carries an index strictly larger than $t$ and is therefore held fixed by the operator. Each component derivative is thus zero, and the demands $D_1,\dots,D_u$ have been absorbed entirely into the conditioning event $\{E_u=0\}$, so the vector $\pd S_{u+1}/\partial A_t$ vanishes.
\end{proof}

\InfluenceTraceProposition*
\begin{proof}
\noindent\textbf{Before and at arrival.}\quad Since an order placed in period $t$ arrives only in period $t+L$, \Cref{lem:onset} gives $\pd I_{t+k}/\partial A_t = 0$ for $k < L$, and $\pd I_{t+L}/\partial A_t = 1$ because $I_{t+L} = E_{t+L-1} + A_t$.
 
\noindent\textbf{Propagation.}\quad For $j \ge L$ the order $A_{t+j+1-L}$ appearing in
$I_{t+j+1} = [I_{t+j} - D_{t+j}]^+ + A_{t+j+1-L}$ has index $t+j+1-L \ge t+1$ and is therefore held fixed by the operator $\pd$. The map $x \mapsto [x - D]^+$ is differentiable off the point $x = D$, and selecting the zero subgradient there yields
\begin{equation} \label{eq:local-deriv}
  \frac{\pd I_{t+j+1}}{\partial I_{t+j}} = \ind\{I_{t+j} > D_{t+j}\} = \ind\{E_{t+j} > 0\}.
\end{equation}
The exceptional event $\{I_{t+j} = D_{t+j} > 0\}$ is null, and on the remaining exceptional event $\{I_{t+j} = D_{t+j} = 0\}$ both expressions in \Cref{eq:local-deriv} equal zero, so the latter holds almost surely. Fix $k>L$ and chain \Cref{eq:local-deriv} along the periods $t+L,t+L+1,\dots,t+k-1$. Since the dependence of $I_{t+k}$ on $A_t$ passes exclusively through the scalar chain $A_t\mapsto I_{t+L}\mapsto I_{t+L+1}\mapsto\dots\mapsto I_{t+k}$, in which every other input is held fixed by $\pd$, the chain rule gives
\begin{equation*}
    \begin{aligned}
    \frac{\pd I_{t+k}}{\partial A_t}
    &{}=\frac{\pd I_{t+k}}{\partial I_{t+k-1}}\cdot\frac{\pd I_{t+k-1}}{\partial I_{t+k-2}}\cdots\frac{\pd I_{t+L+1}}{\partial I_{t+L}}\cdot\frac{\pd I_{t+L}}{\partial A_t}\\
    &{}=\ind\{E_{t+k-1}>0\}\cdot\ind\{E_{t+k-2}>0\}\cdots\ind\{E_{t+L}>0\}\cdot 1
    =\prod_{j=L}^{k-1}\ind\{E_{t+j}>0\},
    \end{aligned}
\end{equation*}
which is the product formula in \Cref{eq:trace}. For $k=L$ the product is empty and equals one, consistently with $\pd I_{t+L}/\partial A_t=1$.
 
\noindent\textbf{Compact description.}\quad The product equals one if and only if $E_{t+j} > 0$ for every $j \in \{L, \dots, k-1\}$, i.e.\ if and only if no period in $\{t+L, \dots, t+k-1\}$ ends empty, i.e.\ if and only if $\tau_t \ge t+k$. Since the product is $\{0,1\}$-valued, this is exactly $\Phi_{t,k} = \ind\{L \le k \le \tau_t - t\}$. Moreover, $N_t \ge 1$ follows from $\tau_t \ge t+L$.
 
\noindent\textbf{Rewards.}\quad The chain rule identity in \Cref{eq:chain} holds almost surely because, by the reward function \eqref{eq:reward_function}, rewards depend on $A_t$ only through the inventory level. Differentiating \Cref{eq:pseudo_cost_function} gives $\partial C_u/\partial I_u = h\ind\{I_u > D_u\} - b\ind\{I_u < D_u\}$ off the event $\{I_u = D_u\}$, and \Cref{eq:reward_function} is a positive affine map of $-C_u$ with slope $1/(h+b)U$, which yields the closed form.
 
\noindent\textbf{Stopping time and observability.}\quad We have $\{\tau_t \le u\} = \bigcup_{j=t+L}^{u}\{E_j = 0\} \in \mathcal{G}_u$, so $\tau_t$ is a stopping time. Moreover $E_j = I_j - \min\{I_j, D_j\}$ is the difference between the on-hand inventory and the realized sales, both of which are observed, so $\{E_j = 0\}$ is observable. In particular, $\tau_t$ is measurable with respect to the sub-filtration generated by states, actions, and sales, which is what the algorithm has access to.
\end{proof}

\subsection{Proof of \Cref{thm:unbiased}} \label{app:thm_unbiased_proof}
The first two parts of \Cref{thm:unbiased} are proved as term-wise identities, of the form $\E[\psi_t G_t]=\E[\psi_t Q^{\pi_{\theta}}(S_t,A_t)]$ for each $t\le T-L$. The estimator-level statements $\E[\hat g]=\nabla_\theta J(\theta)$ then follow by multiplying by $\gamma^{t-1}$ and summing over $t\le T-L$, and are understood disregarding the residual suppressed in \Cref{sec:policy_gradient}. The estimator sums only $t\le T-L$ whereas $\nabla_\theta J(\theta)$ in \Cref{eq:policy_gradient_theorem} sums over all $t$, and by \Cref{lem:trunc}\,(i) the omitted tail is bounded in norm by $\Psi\gamma^{T-L}(1-\gamma)^{-2}$.

In the next lemma we unroll the backward recursion of \Cref{eq:H-recursion} and identify which multiplier each summand receives.

\begin{lemma}[Weight expansion of a state-dependent $\lambda$-recursion] \label{lem:expansion}
    Fix a start index $s$ with $1 \leq s \leq T+1$, let $(\lambda_u)_{u=s}^{T}$ take values in $[0,1]$, and let $(x_u)_{u=s+1}^{T+1}$ be arbitrary reals. Define
    \begin{equation*}
        \Delta_{T+1} \coloneqq x_{T+1}, \qquad
        \Delta_u \coloneqq \gamma\lambda_u\Delta_{u+1} + \gamma(1-\lambda_u)\,x_{u+1}, \quad s \leq u \leq T.
    \end{equation*}
    Then, with the interior and the boundary weight
    \begin{equation}\label{eq:weights}
        W_{s,u'} \coloneqq \gamma^{u'-s+1}\Bigl(\prod_{j=s}^{u'-1}\lambda_j\Bigr)(1-\lambda_{u'}), \qquad
        W_s \coloneqq \gamma^{T+1-s}\prod_{j=s}^{T}\lambda_j,
    \end{equation}
    we have
    \begin{equation}\label{eq:weight-expansion}
        \Delta_s = \sum_{u'=s}^{T} W_{s,u'}\,x_{u'+1} + W_s\,x_{T+1}.
    \end{equation}
    All weights are non-negative and bounded by one. If $\lambda_j$ is $\mathcal{G}_j$-measurable for every $j$, then $W_{s,u'}$ is $\mathcal{G}_{u'}$-measurable and $W_s$ is $\mathcal{G}_T$-measurable.
\end{lemma}

\begin{proof}
    The proof is by backward induction on the start index $s$.
    
    \noindent\textbf{Base case $s = T+1$.}\quad The sum in \Cref{eq:weight-expansion} is empty and the product in $W_{T+1}$ is empty, so $W_{T+1} = \gamma^0 = 1$ and the right-hand side reduces to $x_{T+1} = \Delta_{T+1}$.

    \noindent\textbf{Induction step.}\quad Let $s \le T$ and assume \Cref{eq:weight-expansion} holds with start index $s+1$, that is
    \begin{equation*}
      \Delta_{s+1} = \sum_{u'=s+1}^{T} \gamma^{u'-s}\Bigl(\prod_{j=s+1}^{u'-1}\lambda_j\Bigr)(1-\lambda_{u'})\,x_{u'+1} + \gamma^{T-s}\Bigl(\prod_{j=s+1}^{T}\lambda_j\Bigr)x_{T+1}.
    \end{equation*}
    Substituting this into $\Delta_s = \gamma\lambda_s\Delta_{s+1} + \gamma(1-\lambda_s)x_{s+1}$, every weight of the hypothesis acquires the factor $\gamma\lambda_s$, and
    \begin{equation*}
      \gamma\lambda_s\cdot\gamma^{u'-s}\prod_{j=s+1}^{u'-1}\lambda_j = \gamma^{u'-s+1}\prod_{j=s}^{u'-1}\lambda_j,
      \qquad
      \gamma\lambda_s\cdot\gamma^{T-s}\prod_{j=s+1}^{T}\lambda_j = \gamma^{T+1-s}\prod_{j=s}^{T}\lambda_j,
    \end{equation*}
    which are the interior and the boundary weight of \Cref{eq:weights} at start index $s$. The remaining term $\gamma(1-\lambda_s)x_{s+1}$ supplies the summand at $u' = s$, since evaluating $W_{s,u'}$ at $u' = s$ leaves an empty product and gives $W_{s,s} = \gamma(1-\lambda_s)$. This is \Cref{eq:weight-expansion} at start index $s$, which completes the induction.
    
    All weights are non-negative and bounded by one, since $\gamma \in (0,1)$ and every remaining factor lies in $[0,1]$. The weight $W_{s,u'}$ involves only $\lambda_s,\dots,\lambda_{u'}$ and $W_s$ only $\lambda_s,\dots,\lambda_T$, so under adaptedness they are $\mathcal{G}_{u'}$- and $\mathcal{G}_T$-measurable.
\end{proof}

\UnbiasednessTheorem*
\begin{proof}
\noindent\textbf{Part (i).}\quad The score $\psi_t$ is $\sigma(S_t,A_t)$-measurable by \Cref{eq:score_function}, the return $\Gpre_t$ satisfies $0\le\Gpre_t\le(1-\gamma)^{-1}$, and $\E\|\psi_t\|<\infty$, so $\E[\|\psi_t\|\Gpre_t]<\infty$ and \Cref{lem:pullout} applies with $\mathcal{F}=\sigma(S_t,A_t)$ and again with $\mathcal{F}=\sigma(S_t)$. Conditioning first on $(S_t,A_t)$ and then on $S_t$, and using \Cref{lem:onset} for the middle equality and $\E[\psi_t\mid S_t]=0$ for the last, we get
\[
    \E[\psi_t\Gpre_t] =\E\bigl[\psi_t \E[\Gpre_t \mid S_t,A_t]\bigr]
    =\E\bigl[\psi_t \E[\Gpre_t \mid S_t]\bigr]
    =\E\bigl[\E[\psi_t\mid S_t] \E[\Gpre_t\mid S_t]\bigr] = 0.
\] 
Using \Cref{lem:pullout} once more together with $\E[G_t\mid S_t,A_t]=Q^{\pi_\theta}(S_t,A_t)$, we obtain
\[
    \E[\psi_t\Gshift_t]=\E[\psi_t G_t]-\E[\psi_t\Gpre_t]=\E\bigl[\psi_t\,\E[G_t\mid S_t,A_t]\bigr]=\E[\psi_t Q^{\pi_\theta}(S_t,A_t)].
\]
Summing $\gamma^{\,t-1}$ times this identity over $t\le T-L$ and comparing with \Cref{eq:policy_gradient_theorem}, the difference is the residual bounded by \Cref{lem:trunc}\,(i).
 
\noindent\textbf{Part (ii).}\quad Write $\eta_{u+1}\coloneqq V^{\pi_\theta}(S_{u+1})-G_{u+1}$ as in \Cref{lem:mds}. Set $\Delta_u\coloneqq\Gl_u-G_u$ for $t+L\le u\le T+1$. Subtracting $G_u=R_u+\gamma G_{u+1}$ from \Cref{eq:H-recursion} gives for $u\le T$,
\begin{align}
    \Delta_u &=\gamma\bigl[\lambda_u\Gl_{u+1}+(1-\lambda_u)V^{\pi_\theta}(S_{u+1})-G_{u+1}\bigr] \notag \\
    &{}=\gamma\bigl[\lambda_u\bigl(\Gl_{u+1}-G_{u+1}\bigr)+(1-\lambda_u)\bigl(V^{\pi_\theta}(S_{u+1})-G_{u+1}\bigr)\bigr] \notag \\
    &=\gamma\lambda_u\Delta_{u+1}+\gamma(1-\lambda_u)\eta_{u+1},
    \qquad
    \Delta_{T+1}=V^{\pi_\theta}(S_{T+1})-G_{T+1}=\eta_{T+1},
    \label{eq:deltarec}
\end{align}
where the terminal identity uses $\Gl_{T+1}=\hat{V}(S_{T+1})=V^{\pi_\theta}(S_{T+1})$. This is the recursion of \Cref{lem:expansion} with $x_{u+1} = \eta_{u+1}$. \Cref{lem:expansion} gives
\[
    \Delta_{t+L}=\sum_{u'=t+L}^{T}W_{t+L,u'}\,\eta_{u'+1}+W_{t+L}\,\eta_{T+1},
\]
a finite sum in which every weight is non-negative, bounded by one, and $\mathcal{G}_{u'}$-measurable, because each $\lambda_j$ with $j\le u'$ is $\mathcal{G}_j\subseteq\mathcal{G}_{u'}$-measurable by hypothesis.
 
Fix a summand $W\eta_{u'+1}$ with $W$ non-negative and $\mathcal{G}_{u'}$-measurable. Since $u'\ge t+L>t$, the score $\psi_t$ is also $\mathcal{G}_{u'}$-measurable, so $\psi_tW$ is $\mathcal{G}_{u'}$-measurable, and $\E[\norm{\psi_tW}\,|\eta_{u'+1}|]\le(1-\gamma)^{-1}\E\norm{\psi_t}<\infty$. \Cref{lem:pullout} with $\mathcal{F}=\mathcal{G}_{u'}$ and then \Cref{lem:mds} give
\[
    \E\big[\psi_t W\eta_{u'+1}\big]=\E\big[\psi_t W\E[\eta_{u'+1}\mid\mathcal{G}_{u'}]\big]=0 .
\]
The same applies to the boundary term. Summing the finitely many terms, we obtain $\E[\psi_t\Delta_{t+L}]=0$.
Moreover, it holds $\Delta_{t+L}=G^{\lambda}_{t+L}-G_{t+L}$ by definition, so $\E[\psi_t G^{\lambda}_{t+L}]=\E[\psi_tG_{t+L}]$. Multiplying by the deterministic constant $\gamma^L$ and using $\Gboot_t=\gamma^LG^\lambda_{t+L}$ from \Cref{eq:ginfl} together with $\Gshift_t=\gamma^LG_{t+L}$ from \Cref{eq:decomposition} yields
\[
    \E\big[\psi_t \Gboot_t\big]=\E\big[\psi_t \Gshift_t\big],
\]
and the second identity of the claim is part (i).

\noindent\textbf{Part (iii).}\quad 
We first describe how $\Gboot_t$ depends on the critic in general, then specialize to $\lambda=0$, where the dependence collapses onto a single term. The recursion \eqref{eq:H-recursion} is affine in $\hat V$, and the schedule $\lambda_u$ of \Cref{eq:lambda-s} depends on the trajectory only through $E_u$, hence not on $\hat V$ at all. Running the recursion twice on the same trajectory, once with $\hat V$ and once with $V^{\pi_{\theta}}$, and subtracting, the reward cancels and
\[
    \widetilde\Delta_u \coloneqq G^\lambda_u(\hat V)-G^\lambda_u(V^{\pi_\theta})
    \quad\text{satisfies}\quad
    \widetilde\Delta_u=\gamma\lambda_u\widetilde\Delta_{u+1}+\gamma(1-\lambda_u)\varepsilon(S_{u+1}),
    \qquad \widetilde\Delta_{T+1}=\varepsilon(S_{T+1}),
\]
where $\varepsilon(\cdot) \coloneqq \hat V(\cdot)-V^{\pi_\theta}(\cdot)$. This is~\Cref{eq:deltarec} with $\eta$ replaced by $\varepsilon$, so \Cref{lem:expansion} applies with the same weights and gives, after multiplying by $\gamma^L$,
\begin{equation}\label{eq:29}
    \Gboot_t\big(\hat V\big)-\Gboot_t\big(V^{\pi_\theta}\big) = \gamma^{L}\Big[\sum_{u'=t+L}^{T}W_{t+L,u'}\,\varepsilon(S_{u'+1})+W_{t+L} \,\varepsilon(S_{T+1})\Big].
\end{equation}
 
Let $\lambda=0$, so by \Cref{eq:lambda-s} $\lambda_u=\ind\{E_u>0\}$. An interior weight $W_{t+L,u'}$ is non-zero if and only if both factors are non-zero. The inequality $\prod_{j=t+L}^{u'-1}\lambda_j\ne0$ requires that no period in $\{t+L,\dots,u'-1\}$ ends empty, and $1-\lambda_{u'}\ne0$ requires $E_{u'}=0$. The two conditions hold simultaneously for one index, namely the first post-arrival stockout $u'=\tau_t$, and only if $\tau_t\le T$. If instead $\tau_t>T$, then every interior weight vanishes and the boundary weight $W_{t+L}=\gamma^{T+1-t-L}$ is the only non-zero one. Since $m_t=\min\{\tau_t,T\}$, both cases are covered by the single statement that the unique non-zero weight equals $\gamma^{m_t+1-t-L}$ and multiplies $\varepsilon(S_{m_t+1})$.

Substituting this into~\Cref{eq:29} with $\hat V\equiv0$, so that $\varepsilon=-V^{\pi_\theta}$, and using $\gamma^{L}\cdot\gamma^{m_t+1-t-L}=\gamma^{m_t+1-t}$, gives
\begin{equation}\label{eq:trunc-identity}
    \Gboot_t(0)=\Gboot_t\big(V^{\pi_\theta}\big)-\gamma^{m_t+1-t} V^{\pi_\theta}(S_{m_t+1}).
\end{equation}
The same identity is visible directly from the forward form \eqref{eq:forward-form}. At $\lambda=0$ that form is a finite reward sum plus $\gamma^{m_t+1-t}\hat V(S_{m_t+1})$, and setting $\hat V\equiv0$ deletes precisely the last term.
 
We multiply~\Cref{eq:trunc-identity} by $\gamma^{t-1}\psi_t$, take expectations and sum over $t\le T-L$. By part (ii), applied to the estimator $\Gboot_t(V^{\pi_\theta})$, whose hypothesis $\hat V=V^{\pi_\theta}$ is satisfied by that estimator and not by $\Gboot_t(0)$, we have $\E[\psi_t \Gboot_t(V^{\pi_\theta})]=\E[\psi_t Q^{\pi_{\theta}}(S_t,A_t)]$, whose weighted sum is $\nabla_\theta J(\theta)$. What remains is the stated identity.
 
For the bound on the order of magnitude, note that $m_t+1-t \geq L+1$. Since $0\le V^{\pi_\theta}\le(1-\gamma)^{-1}$, each summand obeys
\[
    \Big\lVert\gamma^{t-1}\E\big[\psi_t\gamma^{\,m_t+1-t}V^{\pi_\theta}(S_{m_t+1})\big]\Big\rVert
    \le\gamma^{t-1}\gamma^{L+1}(1-\gamma)^{-1}\E\norm{\psi_t}
    \le\Psi\,\gamma^{t-1}\gamma^{L+1}(1-\gamma)^{-1},
\]
and summing over $t\ge1$ contributes $\sum_{t\ge1}\gamma^{t-1}=(1-\gamma)^{-1}$, so the total is bounded in norm by $\Psi\gamma^{L+1}(1-\gamma)^{-2}$.
\end{proof}

\subsection{Proof of \Cref{thm:variance}}
\label{app:thm_variance_proof}
\VarianceTheorem*
\begin{proof}
\noindent\textbf{Part (i).}\quad By \Cref{thm:unbiased}\,(i), we have that $\E[\psi_t G_t]=\E[\psi_t\Gshift_t]$, so the two variances differ only through their second moments. Since $G_t$ and $\Gshift_t$ are scalar, we have that $\norm{\psi_t G_t}^{2}=\norm{\psi_t}^{2}G_t^{2}$, and expanding $G_t=\Gpre_t+\Gshift_t$ gives
\begin{align*}
    \E \bigl[\norm{\psi_t G_t}^{2}\bigr]
    & = \E\bigl[\norm{\psi_t}^{2}\bigl(\Gpre_t+\Gshift_t\bigr)^{2}\bigr] \\
    &{}= \E\bigl[\norm{\psi_t}^{2}(\Gshift_t)^{2}\bigr] + \E\bigl[\norm{\psi_t}^{2}(\Gpre_t)^{2}\bigr] + 2\E\bigl[\norm{\psi_t}^{2}\Gpre_t\Gshift_t\bigr] \\
    &= \E\bigl[\norm{\psi_t}^{2}(\Gshift_t)^{2}\bigr]+\E\bigl[\norm{\psi_t}^{2}\Gpre_t\bigl(\Gpre_t+2\Gshift_t\bigr)\bigr],
\end{align*}
which is \Cref{eq:var-shift}. All expectations are finite because $0\le G_t\le(1-\gamma)^{-1}$ and $\E\left[\norm{\psi_t}^{2}\right]<\infty$. Since $R_u\ge0$ by \Cref{eq:reward_function}, both $\Gpre_t\ge0$ and $\Gshift_t\ge0$, so the second term is non-negative. It is bounded below by $\E\left[ \norm{\psi_t}^2 (\Gpre_t)^2\right]$ and therefore vanishes only if $\norm{\psi_t} \Gpre_t = 0$ almost surely. 
For the lower bound, drop the non-negative cross term and condition on $\mathcal{F}_t\coloneqq\sigma(S_t,A_t)$, with respect to which $\psi_t$ is measurable by \Cref{eq:score_function}. Conditional Jensen applied to the scalar $\Gpre_t$ gives
\[
    \mathbb{E}\big[\|\psi_t\|^2(\Gpre_t)^2\big] =\mathbb{E}\Big[\|\psi_t\|^2\,\mathbb{E}\big[(\Gpre_t)^2\mid\mathcal{F}_t\big]\Big]
    \ge \mathbb{E}\Big[\|\psi_t\|^2\big(\mathbb{E}[\Gpre_t\mid\mathcal{F}_t]\big)^2\Big],
\]
and under the hypothesis
\[
    \E\big[\Gpre_t\mid\mathcal{F}_t\big]=\sum_{k=0}^{L-1}\gamma^k\,\mathbb{E}\big[R_{t+k}\mid S_t,A_t\big] \ge r\,\frac{1-\gamma^L}{1-\gamma},
\]
which gives \Cref{eq:var-shift-lower}.

\noindent\textbf{Part (ii).}\quad We first note that $\Gboot_t(\rho)$ is a member of the family of \Cref{def:bootstrap}. Taking $\lambda_u\coloneqq\ind\{u\neq\rho\}$, which is $\mathcal{G}_u$-measurable because $\{\rho=u\}\in\mathcal{G}_u$, the recursion \eqref{eq:H-recursion} cuts exactly at $u=\rho$ and reproduces \Cref{eq:forward-form} with $m_t$ replaced by $\rho$. Hence \Cref{thm:unbiased}\,(ii) applies and $\E[\psi_t\Gboot_t(\rho)]=\E[\psi_t\Gshift_t]$, so it again suffices to compare second moments.
 
On $\{\rho<\infty\}$, we decompose the untruncated return at $\rho$, yielding
\[
    \Gshift_t = \sum_{j=t+L}^{\rho}\gamma^{\,j-t}R_j+\gamma^{\,\rho+1-t}G_{\rho+1}.
\]
We evaluate $\E[\Gshift_t \mid \mathcal{G}_\rho]$ separately on each event $\{\rho = u\}$ with $u \ge t+L$. These events partition $\{\rho < \infty\}$, so they determine the conditional expectation there. On $\{\rho = u\}$ the stopping-time $\sigma$-algebra $\mathcal{G}_\rho$ agrees with $\mathcal{G}_u$, hence $\ind\{\rho = u\}\, \E[X \mid \mathcal{G}_\rho] = \ind\{\rho = u\}\, \E[X \mid \mathcal{G}_u]$ for every integrable $X$, and we may work with the fixed time $u$.

On $\{\rho = u\}$ the first block equals $\sum_{j=t+L}^{u}\gamma^{\,j-t}R_j$, which is $\mathcal{G}_u$-measurable and therefore passes through the conditional expectation unchanged, while the second block satisfies $\E[G_{u+1}\mid\mathcal{G}_u]=V^{\pi_\theta}(S_{u+1})$ by \Cref{lem:mds}. Hence,
\begin{align*}
    \ind\{\rho=u\}\,\E\bigl[\Gshift_t\mid\mathcal{G}_\rho\bigr]
    &= \ind\{\rho=u\}\Biggl(\sum_{j=t+L}^{u}\gamma^{\,j-t}R_j+\gamma^{\,u+1-t}V^{\pi_\theta}(S_{u+1})\Biggr) \\
    &= \ind\{\rho=u\}\,\Gboot_t(\rho),
\end{align*}
the last equality being the definition \eqref{eq:forward-form} of $\Gboot_t(\rho)$ on the event $\{\rho=u\}$. Summing over $u\ge t+L$ gives \Cref{eq:rao-blackwell} on $\{\rho<\infty\}$. On $\{\rho=\infty\}$ the convention $\Gboot_t(\infty)=\Gshift_t$ makes \Cref{eq:rao-blackwell} hold trivially, since $\Gshift_t$ is $\mathcal{G}_\infty$-measurable.
 
Because $\rho\ge t+L>t$ we have $\mathcal{G}_t\subseteq\mathcal{G}_\rho$, so $\psi_t$ is $\mathcal{G}_\rho$-measurable, and conditional Jensen applied to the scalar $\Gshift_t$ gives
\[
    \E\bigl[\|\psi_t\Gshift_t\|^{2}\bigr] = \E\Bigl[\|\psi_t\|^{2}\,\E\bigl[(\Gshift_t)^{2}\mid\mathcal{G}_\rho\bigr]\Bigr] \geq \E\Bigl[\|\psi_t\|^{2}\bigl(\E[\Gshift_t\mid\mathcal{G}_\rho]\bigr)^{2}\Bigr] = \E\bigl[\|\psi_t\Gboot_t(\rho)\|^{2}\bigr].
\]
Because $\E[(\Gshift_t)^{2}\mid\mathcal{G}_\rho]-\bigl(\E[\Gshift_t\mid\mathcal{G}_\rho]\bigr)^{2}=\Var{\Gshift_t\mid\mathcal{G}_\rho}$ pointwise, the gap between the two sides is
\[
    \E\bigl[\|\psi_t\Gshift_t\|^{2}\bigr]-\E\bigl[\|\psi_t\Gboot_t(\rho)\|^{2}\bigr] = \E\Bigl[\|\psi_t\|^{2}\,\Var{\Gshift_t\mid\mathcal{G}_\rho}\Bigr],
\]
an expectation of a non-negative random variable. It vanishes if and only if $\|\psi_t\|^{2}\Var{\Gshift_t\mid\mathcal{G}_\rho}=0$ almost surely, that is, if and only if the conditional variance vanishes almost surely on the event $\{\psi_t\neq0\}$. A non-negative random variable has zero conditional variance exactly when it coincides with its conditional expectation, and $\E[\Gshift_t\mid\mathcal{G}_\rho]=\Gboot_t(\rho)$ by \Cref{eq:rao-blackwell}, which gives the stated equality condition $\Gshift_t=\Gboot_t(\rho)$ almost surely on $\{\psi_t\neq0\}$.
 
Finally, for any scalar return $X$ we have $\Var{\psi_t X}=\E\|\psi_t X\|^{2}-\|\E[\psi_t X]\|^{2}$. Applying this to $X=\Gshift_t$ and to $X=\Gboot_t(\rho)$ and subtracting, the two subtracted terms cancel because the means agree, as established at the start of this part. The comparison of variances therefore coincides with the comparison of second moments just proved, including the equality condition.
 
\noindent\textbf{Part (iii).}\quad Let $\rho\le\rho'$ be stopping times with $\rho\ge t+L$. Then $\mathcal{G}_\rho\subseteq\mathcal{G}_{\rho'}$, so by \Cref{eq:rao-blackwell} applied to each of the two and by the tower property, we have
\[
    \Gboot_t(\rho)=\E\bigl[\Gshift_t\mid\mathcal{G}_\rho\bigr] = \E\Bigl[\E\bigl[\Gshift_t\mid\mathcal{G}_{\rho'}\bigr]\Big|\,\mathcal{G}_\rho\Bigr] = \E\bigl[\Gboot_t(\rho')\mid\mathcal{G}_\rho\bigr].
\]
Since $\rho\ge t+L>t$, the score $\psi_t$ is $\mathcal{G}_\rho$-measurable, so conditional Jensen applies to the scalar $\Gboot_t(\rho')$ as in part~(ii), and gives
\[
    \E\bigl[\|\psi_t\Gboot_t(\rho)\|^{2}\bigr] =\E\Bigl[\|\psi_t\|^{2}\bigl(\E[\Gboot_t(\rho')\mid\mathcal{G}_\rho]\bigr)^{2}\Bigr] \leq \E\Bigl[\|\psi_t\|^{2}\E\bigl[(\Gboot_t(\rho'))^{2}\mid\mathcal{G}_\rho\bigr]\Bigr] =\E\bigl[\|\psi_t\Gboot_t(\rho')\|^{2}\bigr].
\]
Moreover, $\rho' \ge \rho \ge t+L$, so \Cref{thm:unbiased}\,(ii) applies to both stopping times and gives
\begin{equation*}
  \E\bigl[\psi_t \Gboot_t(\rho)\bigr]
  = \E\bigl[\psi_t \Gshift_t\bigr]
  = \E\bigl[\psi_t \Gboot_t(\rho')\bigr].
\end{equation*}
For any scalar return $X$ we have $\Var{\psi_t X} = \E\left[\lVert \psi_t X \rVert^{2}\right] - \lVert \E[\psi_t X] \rVert^{2}$, and by the display above the subtracted term is the same for $\rho$ and for $\rho'$. Subtracting it therefore transfers the inequality from second moments to variances.
\end{proof}

\section{Details on Experimental Study} \label{app:experiments}

\subsection{Training Specifications}\label{app:training_specs}

\paragraph{Policy Parameterization.}
The parameterization below is one admissible choice among many possible policy classes. Since the action set $\mathcal{A}$ is a bounded interval that varies with the state, we parameterize the policy on a latent space and push it forward onto the interval. A latent action is drawn as
\begin{equation}\label{eq:latent}
    Z_t = \mu_\theta(S_t) + \sigma\xi_t, \qquad \xi_t\sim\mathcal{N}(0,1),
\end{equation}
independently across periods, where $\mu_\theta$ is a feed-forward network mapping the state to the mean of the latent action and $\sigma > 0$ is a fixed scale parameter that is not learned. The order quantity is
\begin{equation}\label{eq:squash}
    A_t = f_{S_t}(Z_t) \coloneqq (U-P_t)\cdot\frac{\tanh(Z_t)+1}{2}.
\end{equation}
The scaling in \Cref{eq:squash} is state dependent, so the capacity constraint \eqref{eq:action_set} is enforced by construction in every period rather than by clipping, and both $P_t$ and $U$ are known to the decision maker, so the map respects the information structure. We treat $\pi_\theta(\,\cdot\mid S_t)$ as the density of the latent action $Z_t$ and regard the deterministic map $f_{S_t}$ as part of the environment, which is equivalent to parameterizing the pushforward density on $\mathcal{A}(S_t)$ but yields the score in closed form $\psi_t = \nabla_\theta\mu_\theta(S_t) \xi_t /\sigma$.~\footnote{\Cref{eq:squash} maps onto the open interval $(0, U-P_t)$, so the policy cannot represent $A_t = 0$ exactly but only approach it. This does not affect the comparison since the cost is Lipschitz in the order quantity, so ordering $\varepsilon$ rather than nothing costs $\mathcal{O}(\varepsilon)$ per period.}

\paragraph{Architecture and Initialization.}
All learning policies are feed-forward networks with a single hidden layer of $20$ units and ReLU activations. This architecture is identical across configurations, and only the input dimension varies, with $L$ rather than with the configuration. At $L = 25$ we use a wider single hidden layer of 64 units, so that the comparison at the largest lead time is not confounded with network capacity. Hidden-layer weights use Xavier uniform initialization.
 
\paragraph{Training Procedure.}
Training maximizes the expected infinite-horizon discounted return \eqref{eq:objective} under the reward \eqref{eq:reward_function} by stochastic gradient ascent with Adam \citep{kingma2014adam}, using returns accumulated over complete rollouts to weight the score. Sampling via \Cref{eq:latent} generates actions only. All estimators in the ablation are score function estimators and no gradient is propagated through the sampling path or the simulator, which is what distinguishes them from the pathwise references in \Cref{tab:information}. We use no gradient-norm clipping in the ablation, since clipping would compress precisely the gradient realizations whose magnitude the shift is designed to reduce and would therefore perform part of the variance reduction under study. 
All configurations on an instance share the demand stream, the action-noise stream, and the network initialization, so the seed index identifies matched runs and every cost comparison is paired. \Cref{tab:hyperparameters} collects the hyperparameters.
 
\paragraph{Discounting.}
The training convention $\gamma = 1 - \tfrac{1}{10L}$ holds the effective horizon $(1-\gamma)^{-1}$ at $10L$ periods, an order of magnitude above the lead time, so that instances with different $L$ are trained at a comparable planning horizon. Evaluation is undiscounted throughout, on the average cost \eqref{eq:avgcost}.
We drop the prefactor $\gamma^{t-1}$ from all estimators. Retaining it is exact for the discounted objective \eqref{eq:objective}, but at $\gamma = 1-\tfrac{1}{10L}$ it down-weights the end of a rollout by many orders of magnitude, whereas the evaluation criterion \eqref{eq:avgcost} weights all periods equally. Dropping it corresponds to an average-reward weighting and is the convention used in practice \citep{thomas2014bias,nota2019policy}.
 
\paragraph{Rollout Boundary and Warm-Up.}
The inventory system has no terminating state, so a rollout is a finite window of an ongoing process. The rollout boundary is therefore treated as a bootstrapping epoch through the stopping time $m_t = \min\{\tau_t, T\}$ of \Cref{def:bootstrap}, so no transitions are discarded and, by \Cref{thm:unbiased}\,(ii), under an exact critic no truncation bias enters the inner return. For REINFORCE, where no value estimate is available, the last $L$ transitions of each rollout are discarded instead. Conversely, restarting every rollout from the zero state would bias training toward the transient, so we carry the terminal state of each rollout into the next and discard a warm-up prefix from the gradient computation.

\paragraph{Entropy Regularization.}
With $\sigma^{2}$ fixed the entropy of the latent Gaussian does not depend on $\theta$, and the entropy of the transformed action depends on $\theta$ only through $\E\bigl[\log \abs{f'_{S_t}(Z_t)}\bigr]$, which is largest where the squashing function is steepest, that is, at the midpoint of the admissible interval. Such a term would bias order quantities toward $(U-P_t)/2$ rather than promote exploration. Therefore, we use no entropy regularization and exploration is controlled by $\sigma^{2}$ instead.

\paragraph{Fitted Critic.} At each checkpoint, the fitted critic is estimated from $N$ rollouts under the frozen policy that are drawn with a different seed from the pool used for the variance and bias estimates, so the critic is never evaluated on its own training data. The features are a constant, the components of the state and their squares, each divided by the capacity $U$. The coefficients are obtained by least-squares regression of the realized discounted returns on these features, and the resulting estimate is clipped to the feasible range $[0, 1/(1-\gamma)]$. The delay-aware baseline $\E[\Gshift_t \mid S_t]$ is estimated in the same way.

\begin{table}[t]
\caption{Training hyperparameters.}
\label{tab:hyperparameters}
\centering
\small
\begin{tabular}{@{}ll@{}}
    \toprule
    Hyperparameter & Value \\
    \midrule
    Discount factor $\gamma$, training       & $1 - \tfrac{1}{10L}$ \\
    Discount factor $\gamma$, variance study & $0.95$, fixed across $L$ \\
    Bootstrapping parameter $\lambda$        & $\{0,\,0.5,\,0.75,\,0.9,\,0.97,\,1\}$ \\
    Latent action standard deviation $\sigma$ & $0.1$ \\
    Hidden layers $\times$ units            & $1\times 20$ and $1 \times 64$ at $L=25$ \\
    Learning rate $\alpha$ (Adam)           & $5\times 10^{-4}$ \\
    Gradient-norm clipping                  & none \\
    Entropy regularization coefficient      & $0$ \\
    Rollout length $T$                      & $\max\{500,\,100L\}$ periods \\
    Rollouts per gradient update            & $16$ \\
    Gradient updates per run                & $5{,}000$ \\
    Warm-up prefix discarded                & $\max\{50,\,5L\}$ periods \\
    Initial state $S_1$                     & $\left( 0,\dots , 0 \right)$ \\
    Initial mean order quantity             & $\E[D]$ \\
    Evaluation interval                     & every $100$ updates \\
    Evaluation length $T_{\mathrm{eval}}$ & $10^{4}$ periods \\
    Checkpoint interval (diagnostics) & every 1{,}000 updates \\
    Rollouts per diagnostic pool $N$ & 4{,}096 \\
    Seeds per configuration and instance & 20 \\
    \bottomrule
\end{tabular}
\end{table}

\subsection{Additional Results}\label{app:results}

We report the per-instance results behind the pooled numbers of \Cref{sec:results}. All values come from the same run with 20 seeds per configuration and ($L,b,F$) instance. Demand distributions are truncated normal (N), uniform (U), gamma (G) and exponential (E), indexed by their coefficient of variation.

\paragraph{Cost per Instance.}
\Cref{tab:cost} lists the median final cost relative to the anchor for the baselined configurations and the three trained GAE references. \BEPGL{0}-b is the cheapest member of the ablation on every instance. Against the best GAE trace chosen per instance in hindsight, it is cheaper or tied on 8 of 17 instances and never more than $0.3\%$ more expensive. \Cref{tab:percell} gives the paired gains of \BEPGL{0}-b per instance. In the area under the learning curve it is cheaper than REINFORCE-b and \BEPGL{1}-b on every instance and, except at $L=25$, on every seed.

\begin{table}[ht]
  \centering
  \small
  \caption{Median final cost over seeds, divided by the anchor of the instance. The anchor is the DP solution where it is tractable and otherwise the better of tuned CO and CBS. Bold marks the lowest value in each row.}
  \label{tab:cost}
  \setlength{\tabcolsep}{3.5pt}
  \begin{tabular}{@{}rrlccccccc@{}}
    \toprule
    $L$ & $b$ & Demand & REINFORCE-b & \BEPGL{1}-b & \BEPGL{0}-b & GAE(0.95) & GAE(0.99) & GAE(1) & Anchor \\
    \midrule
     1 &  9 & N 0.40 & 1.063 & 1.056 & \textbf{1.047} & 1.048 & 1.049 & 1.050 & DP \\
     2 &  9 & N 0.40 & 1.073 & 1.071 & \textbf{1.051} & 1.052 & 1.055 & 1.055 & DP \\
     5 &  9 & N 0.40 & 1.070 & 1.072 & 1.052 & \textbf{1.051} & 1.054 & 1.054 & CBS \\
    10 &  9 & N 0.40 & 1.056 & 1.055 & 1.037 & \textbf{1.035} & \textbf{1.035} & 1.037 & CBS \\
    25 &  9 & N 0.40 & 1.095 & 1.110 & \textbf{1.038} & 1.043 & \textbf{1.038} & 1.039 & CO \\
    \midrule
     5 &  1 & N 0.40 & 1.062 & 1.058 & \textbf{1.043} & \textbf{1.043} & \textbf{1.043} & \textbf{1.043} & CO \\
     5 &  4 & N 0.40 & 1.042 & 1.044 & 1.030 & \textbf{1.028} & 1.030 & 1.030 & CBS \\
     5 & 19 & N 0.40 & 1.074 & 1.081 & \textbf{1.049} & \textbf{1.049} & 1.052 & 1.053 & CBS \\
    \midrule
     5 &  9 & N 0.20 & 1.137 & 1.139 & 1.113 & \textbf{1.110} & 1.115 & 1.117 & CBS \\
     5 &  9 & N 0.57 & 1.047 & 1.048 & \textbf{1.030} & 1.031 & 1.033 & 1.034 & CBS \\
     5 &  9 & U 0.23  & 1.102 & 1.100 & 1.082 & \textbf{1.079} & 1.082 & 1.084 & CBS \\
     5 &  9 & U 0.46  & 1.057 & 1.057 & 1.041 & \textbf{1.039} & 1.041 & 1.043 & CBS \\
     5 &  9 & U 0.58  & 1.045 & 1.045 & \textbf{1.023} & 1.024 & 1.026 & 1.027 & CBS \\
     5 &  9 & G 0.20  & 1.133 & 1.142 & 1.108 & \textbf{1.107} & 1.110 & 1.111 & CBS \\
     5 &  9 & G 0.40  & 1.074 & 1.066 & 1.045 & \textbf{1.044} & 1.045 & 1.046 & CBS \\
     5 &  9 & G 0.58  & 1.038 & 1.042 & 1.028 & \textbf{1.026} & 1.027 & 1.028 & CBS \\
     5 &  9 & E 1.00  & 1.012 & 1.012 & \textbf{1.000} & \textbf{1.000} & 1.001 & 1.002 & CBS \\
    \bottomrule
  \end{tabular}
\end{table}

\begin{table}[ht]
  \centering
  \small
  \caption{Paired gains of \BEPGL{0}-b per instance. The quantity $\Delta \coloneqq (\bar{C}_{\mathrm{ref}} - \bar{C})/\bar{C}_{\mathrm{ref}}$ is the mean paired cost reduction, so positive values favor \BEPGL{0}-b. Wins is the fraction of the 20 seeds on which {\BEPGL{0}-b} is cheaper. The speedup is the ratio of environment interactions needed to reach the median final cost of REINFORCE-b.}
  \label{tab:percell}
  \setlength{\tabcolsep}{4pt}
  \begin{tabular}{@{}rrlrrrrrr@{}}
    \toprule
    & & & \multicolumn{3}{c}{vs.\ REINFORCE-b} & \multicolumn{1}{c}{vs.\ \BEPGL{1}-b} & \multicolumn{2}{c}{vs.\ GAE(0.95)} \\
    \cmidrule(lr){4-6}\cmidrule(lr){7-7}\cmidrule(lr){8-9}
    $L$ & $b$ & Demand & AUC $\Delta$ & Wins & Speedup & AUC $\Delta$ & Terminal $\Delta$ & Wins \\
    \midrule
     1 &  9 & N 0.40 & $+1.88\%$ & 1.00 & 1.79 & $+1.20\%$ & $+0.09\%$ & 0.90 \\
     2 &  9 & N 0.40 & $+1.93\%$ & 1.00 & 2.47 & $+1.74\%$ & $+0.03\%$ & 0.55 \\
     5 &  9 & N 0.40 & $+4.30\%$ & 1.00 & 2.67 & $+4.81\%$ & $+0.01\%$ & 0.65 \\
    10 &  9 & N 0.40 & $+8.97\%$ & 1.00 & 4.00 & $+9.32\%$ & $-0.42\%$ & 0.00 \\
    25 &  9 & N 0.40 & $+13.81\%$ & 0.80 & 4.86 & $+13.90\%$ & $+4.30\%$ & 0.90 \\
    \midrule
     5 &  1 & N 0.40 & $+2.43\%$ & 1.00 & 1.00 & $+2.69\%$ & $-0.18\%$ & 0.00 \\
     5 &  4 & N 0.40 & $+3.27\%$ & 1.00 & 5.00 & $+3.60\%$ & $-0.17\%$ & 0.05 \\
     5 & 19 & N 0.40 & $+5.56\%$ & 1.00 & 2.83 & $+6.41\%$ & $-0.04\%$ & 0.50 \\
    \midrule
     5 &  9 & N 0.20 & $+9.19\%$ & 1.00 & 2.67 & $+10.47\%$ & $-0.27\%$ & 0.10 \\
     5 &  9 & N 0.57 & $+2.77\%$ & 1.00 & 4.25 & $+2.92\%$ & $+0.05\%$ & 0.75 \\
     5 &  9 & U 0.23  & $+9.29\%$ & 1.00 & 2.00 & $+10.96\%$ & $-0.11\%$ & 0.20 \\
     5 &  9 & U 0.46  & $+3.27\%$ & 1.00 & 2.25 & $+3.79\%$ & $+0.06\%$ & 0.70 \\
     5 &  9 & U 0.58  & $+2.74\%$ & 1.00 & 4.50 & $+3.16\%$ & $+0.06\%$ & 0.80 \\
     5 &  9 & G 0.20  & $+10.54\%$ & 1.00 & 2.50 & $+11.63\%$ & $-0.22\%$ & 0.10 \\
     5 &  9 & G 0.40  & $+4.07\%$ & 1.00 & 3.00 & $+4.45\%$ & $-0.07\%$ & 0.25 \\
     5 &  9 & G 0.58  & $+2.36\%$ & 1.00 & 3.43 & $+2.58\%$ & $-0.04\%$ & 0.30 \\
     5 &  9 & E 1.00  & $+1.37\%$ & 1.00 & 6.00 & $+1.48\%$ & $-0.08\%$ & 0.30 \\
    \bottomrule
  \end{tabular}
\end{table}

\paragraph{Structural Diagnostics.}
\Cref{tab:structural} reports the influence window $N_t$ and the stockout statistics of the diagnostic run of \BEPGL{0} without baseline at its first and last checkpoint. The share of windows closed by the rollout boundary is the share of decisions for which \BEPGL{0} and \BEPGL{1} coincide, and $n$ is the number of stockouts per effective horizon $1/(1-\gamma)$. At the first checkpoint the boundary closes almost no windows on any instance, so the bootstrap binds for nearly every decision. At the last checkpoint the picture depends on the instance. At low demand variability the policy rarely stocks out and the windows become long. At $b=19$ most windows even end at the rollout boundary, so \BEPGL{0} approaches \BEPGL{1}. At $b=1$ and for the more variable demand distributions, stockouts remain frequent and the bootstrap keeps binding.

\begin{table}[ht]
  \centering
  \small
  \caption{Structural diagnostics of the diagnostic run at the first and the last checkpoint. Cost is the cost of the \BEPGL{0} diagnostics run relative to the anchor. Stockouts is the fraction of periods with a stockout. Boundary is the fraction of influence windows closed by the rollout boundary rather than by a stockout. The row marked ws is the warm-started $\lambda$ frontier instance.}
  \label{tab:structural}
  \setlength{\tabcolsep}{3.5pt}
  \begin{tabular}{@{}rrl rrrr rrrrr@{}}
    \toprule
    & & & \multicolumn{4}{c}{First checkpoint} & \multicolumn{5}{c}{Last checkpoint} \\
    \cmidrule(lr){4-7}\cmidrule(lr){8-12}
    $L$ & $b$ & Demand & Cost & Stockouts & Mean $N_t$ & $n$ & Cost & Stockouts & Mean $N_t$ & Boundary & $n$ \\
    \midrule
     1 &  9 & N 0.40 & 2.19 & 0.233 & 8.0 & 2.3 & 1.14 & 0.148 & 11.1 & 0.021 & 1.5 \\
     2 &  9 & N 0.40 & 2.31 & 0.642 & 1.8 & 12.8 & 1.11 & 0.046 & 37.5 & 0.081 & 0.9 \\
     5 &  9 & N 0.40 & 2.40 & 0.711 & 1.6 & 35.6 & 1.09 & 0.175 & 11.5 & 0.022 & 8.8 \\
    10 &  9 & N 0.40 & 2.41 & 0.723 & 1.6 & 72.3 & 1.31 & 0.595 & 2.2 & 0.001 & 59.5 \\
    25 &  9 & N 0.40 & 2.50 & 0.796 & 1.4 & 199.0 & 1.98 & 0.200 & 15.8 & 0.006 & 50.0 \\
    \midrule
     5 &  1 & N 0.40 & 1.07 & 0.746 & 1.5 & 37.3 & 1.09 & 0.733 & 1.5 & 0.001 & 36.7 \\
     5 &  4 & N 0.40 & 1.56 & 0.676 & 1.7 & 33.8 & 1.06 & 0.198 & 9.9 & 0.018 & 9.9 \\
     5 & 19 & N 0.40 & 3.62 & 0.679 & 1.7 & 34.0 & 1.15 & 0.012 & 215.2 & 0.809 & 0.6 \\
     5 & 19 & N 0.40 (ws) & 1.03 & 0.087 & 19.9 & 4.3 & 1.08 & 0.016 & 124.2 & 0.361 & 0.8 \\
    \midrule
     5 &  9 & N 0.20 & 5.05 & 0.894 & 1.1 & 44.7 & 1.21 & 0.062 & 35.3 & 0.076 & 3.1 \\
     5 &  9 & N 0.57 & 1.57 & 0.478 & 3.1 & 23.9 & 1.08 & 0.341 & 5.0 & 0.008 & 17.1 \\
     5 &  9 & U 0.23  & 4.54 & 0.863 & 1.2 & 43.2 & 1.14 & 0.068 & 29.2 & 0.061 & 3.4 \\
     5 &  9 & U 0.46  & 1.91 & 0.559 & 2.3 & 27.9 & 1.11 & 0.318 & 5.6 & 0.009 & 15.9 \\
     5 &  9 & U 0.58  & 1.54 & 0.551 & 2.3 & 27.5 & 1.07 & 0.349 & 5.0 & 0.008 & 17.5 \\
     5 &  9 & G 0.20  & 5.27 & 0.954 & 1.1 & 47.7 & 1.17 & 0.087 & 23.0 & 0.047 & 4.3 \\
     5 &  9 & G 0.40  & 2.37 & 0.694 & 1.6 & 34.7 & 1.10 & 0.176 & 10.9 & 0.020 & 8.8 \\
     5 &  9 & G 0.58  & 1.46 & 0.550 & 2.3 & 27.5 & 1.08 & 0.429 & 3.4 & 0.005 & 21.5 \\
     5 &  9 & E 1.00  & 1.06 & 0.277 & 6.3 & 13.8 & 1.04 & 0.158 & 13.3 & 0.026 & 7.9 \\
    \bottomrule
  \end{tabular}
\end{table}

\begin{figure}[ht]
  \centering
  \begin{tikzpicture}
    \begin{axis}[
        width=0.58\textwidth, height=0.40\textwidth,
        xmin=-0.05, xmax=1.08, ymin=0.08, ymax=0.155,
        xtick={0,0.5,0.75,0.9,1}, xticklabels={0,0.5,0.75,0.9,1},
        xlabel={$\lambda$}, ylabel={Variance relative to REINFORCE-b},
        xlabel style={font=\small}, ylabel style={font=\small},
        tick label style={font=\footnotesize},
        ymajorgrids, grid style={gray!25},
        scaled y ticks=false, yticklabel style={/pgf/number format/fixed, /pgf/number format/precision=2},
        legend style={font=\footnotesize, at={(0.03,0.97)}, anchor=north west, draw=none, fill=white, fill opacity=0.85, text opacity=1},
        every axis plot/.append style={thick},
      ]
      \addplot[color=color_blue, mark=*] coordinates {(0,0.08686) (0.5,0.09035) (0.75,0.0947) (0.9,0.09885) (0.97,0.1014) (1,0.1026)};
      \addlegendentry{\BEPG-b, fitted critic}
      \addplot[color=color_blue_light, mark=o, dashed] coordinates {(0,0.1100) (0.5,0.1118) (0.75,0.1151) (0.9,0.1185) (0.97,0.1206) (1,0.1217)};
      \addlegendentry{\BEPG-b, learned critic}
      \addplot[only marks, color=color_orange, mark=triangle*, mark size=3pt] coordinates {(1,0.1233)};
      \addlegendentry{GAE(1), fitted critic}
      \addplot[only marks, color=color_orange, mark=triangle, mark size=3pt, thick] coordinates {(1,0.1459)};
      \addlegendentry{GAE(1), learned critic}
    \end{axis}
  \end{tikzpicture}
  \caption{Gradient variance of \BEPG with the delay-aware baseline over $\lambda$ at the warm-started instance $L=5$, $b=19$. The minimum is at $\lambda=0$ under both critics, as \Cref{thm:variance}\,(iii) predicts.}
  \label{fig:frontier}
\end{figure}
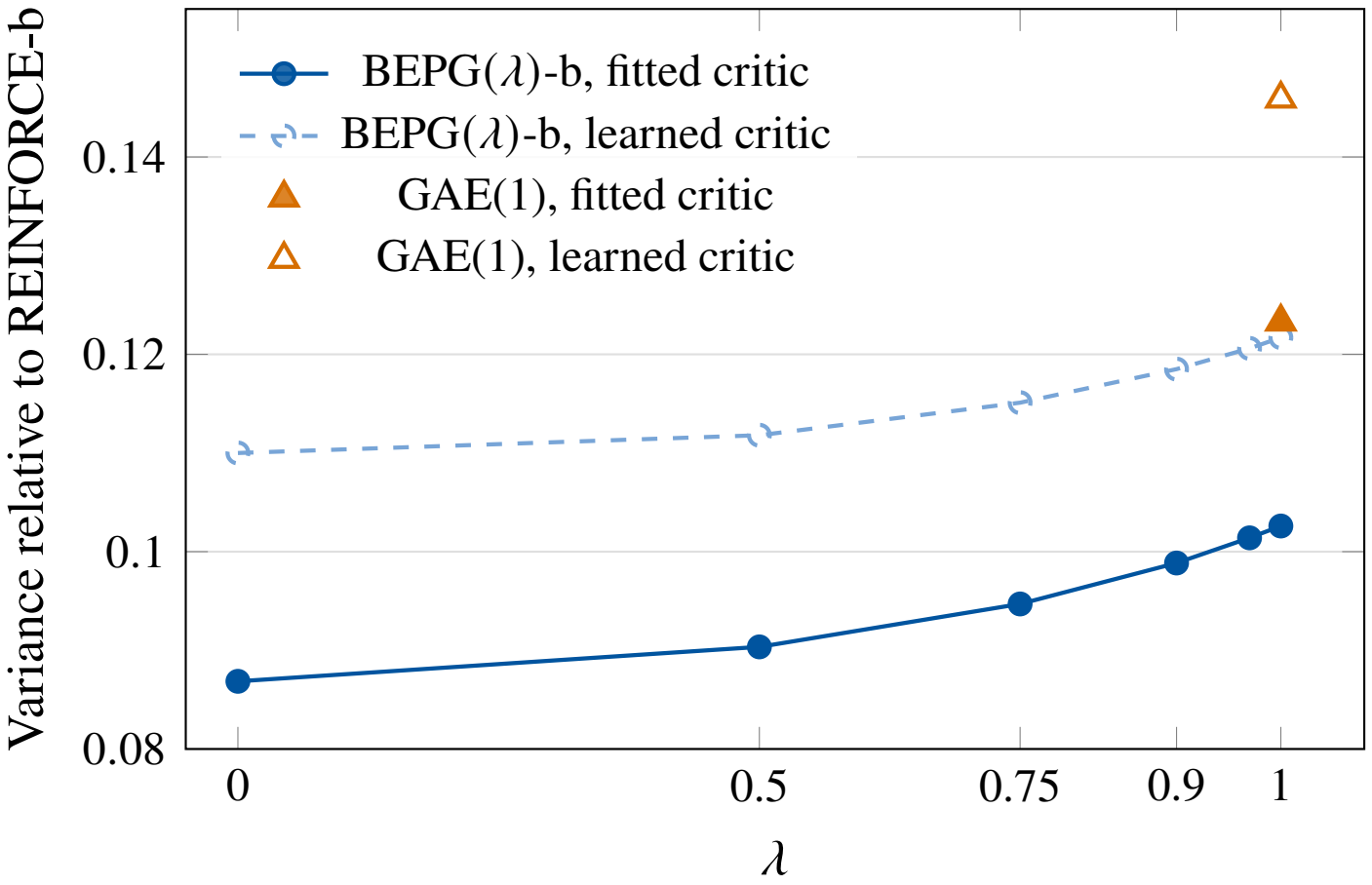

\paragraph{The $\lambda$ Frontier.}
\Cref{tab:frontier} lists the full frontier at the warm-started instance $L=5$, $b=19$, and \Cref{fig:frontier} plots the baselined members. The retained weight puts the structural and the constant trace on a common axis. It is $\lambda^{n}$ for \BEPG, with $n = 0.82$ stockouts per effective horizon, and $\lambda^{1/(1-\gamma)}$ for GAE. The point $\lambda=1$ of \BEPG bootstraps at the rollout boundary in the same way as the interior points. Without this boundary bootstrap, \BEPGL{1}-b truncates the returns of the last decisions of each rollout, which raises its variance to $0.111$ and its cost to $1.046$ times the anchor and would make the endpoint look inconsistent with \Cref{thm:variance}\,(iii).

\begin{table}[ht]
  \centering
  \small
  \caption{The $\lambda$ frontier at the warm-started instance $L=5$, $b=19$. Variance is relative to REINFORCE-b. Bias is the paired deviation from the Monte Carlo direction in standard errors. Cost is the median final cost relative to the anchor.}
  \label{tab:frontier}
  \setlength{\tabcolsep}{4.5pt}
  \begin{tabular}{@{}lrrrrrr@{}}
    \toprule
    & & \multicolumn{2}{c}{Fitted critic} & \multicolumn{2}{c}{Learned critic} & \\
    \cmidrule(lr){3-4}\cmidrule(lr){5-6}
    Method & Retained weight & Variance & Bias & Variance & Bias & Cost \\
    \midrule
    \BEPGL{0}-b    & 0.000 & 0.087 & 1.44 & 0.110 & 1.30 & 1.029 \\
    \BEPGL{0.5}-b  & 0.565 & 0.090 & 1.42 & 0.112 & 1.34 & 1.028 \\
    \BEPGL{0.75}-b & 0.789 & 0.095 & 1.38 & 0.115 & 1.34 & 1.028 \\
    \BEPGL{0.9}-b  & 0.917 & 0.099 & 1.34 & 0.119 & 1.33 & 1.028 \\
    \BEPGL{0.97}-b & 0.975 & 0.101 & 1.32 & 0.121 & 1.31 & 1.029 \\
    \BEPGL{1}-b    & 1.000 & 0.103 & 1.31 & 0.122 & 1.31 & 1.029 \\
    \midrule
    GAE(0.95)      & 0.077 & 0.034 & 1.75 & 0.042 & 0.55 & 1.027 \\
    GAE(0.99)      & 0.605 & 0.082 & 1.13 & 0.098 & 0.00 & 1.029 \\
    GAE(1)         & 1.000 & 0.123 & 0.00 & 0.146 & 0.00 & 1.029 \\
    \bottomrule
  \end{tabular}
\end{table}

